\documentclass[pdflatex,sn-mathphys-num]{sn-jnl}
\usepackage[utf8]{inputenc}
\usepackage[english]{babel}
\usepackage[symbol]{footmisc}
\usepackage{amssymb,amsmath,amsthm,amsfonts,xcolor,enumerate,hyperref,comment,longtable,cleveref}

\usepackage{times}

\usepackage{pdflscape}
\usepackage{ulem}
\usepackage[mathcal]{euscript}
\usepackage{tikz}
\usepackage{array}
\usepackage{hyperref}
\usepackage{cancel}
\usepackage{stmaryrd}

\usetikzlibrary{arrows}

\theoremstyle{plain}

\makeatletter
\theoremstyle{plain}
\@ifundefined{theorem}{\newtheorem{theorem}{Theorem}[section]}{}
\@ifundefined{lemma}{\newtheorem{lemma}[theorem]{Lemma}}{}
\@ifundefined{proposition}{\newtheorem{proposition}[theorem]{Proposition}}{}
\@ifundefined{corollary}{\newtheorem{corollary}[theorem]{Corollary}}{}
\theoremstyle{definition}
\@ifundefined{definition}{\newtheorem{definition}[theorem]{Definition}}{}
\@ifundefined{example}{\newtheorem{example}[theorem]{Example}}{}
\theoremstyle{remark}
\@ifundefined{remark}{\newtheorem{remark}[theorem]{Remark}}{}
\makeatother
\theoremstyle{plain}

\providecommand{\C}{\mathbb{C}}

\usepackage{stmaryrd}
\usepackage{xcolor}

\newcommand{\0}{\theta}

\begin{document}

\title[Measures and Linear Functionals]{Gleason-Type Theorems for AJW-Factors of Type I and Related Jordan Algebras}

\author*[1,2]{\fnm{Farkhodzhon} \sur{Arzikulov}}\email{arzikulovfn@gmail.com}

\affil*[1]{\orgdiv{V.I. Romanovskiy Institute of Mathematics}, \orgname{Uzbekistan Academy of Sciences}, \orgaddress{\street{Olmazor district, University street 9}, \city{Tashkent}, \postcode{100174}, \country{Uzbekistan}}}

\affil[2]{\orgdiv{Mathematics}, \orgname{Andijan State University}, \orgaddress{\street{University 129}, \city{Andijan}, \postcode{170100}, \country{Uzbekistan}}}

\abstract  {We study finitely additive probability measures on projections and their relation to linear functionals and states on Jordan algebras. For rank-two algebras, we characterize all extensions of a probability measure on the projections of $H_2(\mathbb R)$ to the projections of $M_2(\mathbb C)$, describe probability measures on the projections of a spin factor by odd functions on the unit sphere, and give criteria for extension to states in terms of quadratic operators associated with minimal projections. We prove that every AJW-factor of type I is a JBW-factor of type I and describe the space of normal linear functionals on such a factor as the norm-closed linear span of the normal states associated with minimal projections. Finally, we show that on an AJW-algebra of type {\rm I}$_{fin}$ without direct summands of type {\rm I}$_2$, every probability measure on projections extends uniquely to a state, and that the same holds for the algebra $C(X,B(H)_{sa})$, where $X$ is an extremally disconnected compact Hausdorff space and $H$ is a real, complex or quaternionic Hilbert space with $\dim H\geq3$.
}



\maketitle

\section{Introduction}\label{sec:introduction}

The relationship between measures on projections and linear functionals is a
fundamental problem in the theory of operator algebras. Every state on a
unital $JB$-algebra restricts to a finitely additive probability measure on
its projections. The converse problem, whether every such measure is the
restriction of a state, goes back to Gleason's theorem \cite{Gleason}, which
gives a positive answer for the projections of a Hilbert space of dimension at
least three. Mackey's problem of extending bounded finitely additive measures
on the projection lattice of a von Neumann algebra to bounded linear
functionals was settled for algebras without type ${\rm I}_2$ direct summands
by the work of Christensen, Yeadon and Bunce--Wright (see \cite{Christensen},
\cite{BW1992} and the references therein). The Jordan counterpart for
$JBW$-algebras was obtained by Bunce and Wright
\cite{BunceWright1985,BunceWright1989}, and the vector-valued problem for
$JBW^*$-algebras was recently solved by Escolano, Peralta and Villena
\cite{EPV}. The exclusion of type ${\rm I}_2$ is essential: on
$M_2(\mathbb C)$ and on spin factors there are probability measures on
projections that do not arise from states \cite{BunceWright1985}. For the
general theory of Jordan operator algebras and related projection structures
we refer to
\cite{HOS,SAKhCh,Ayupov,Top,Arzikulov1998,Arzikulov1998_SibAdvMath}.

Beyond von Neumann and $JBW$-algebras much less is known. For
$C^*$-algebras the problem is closely related to the quasi-linearity problem
\cite{BW1996}. Hamhalter \cite{Hamhalter} extended the
Mackey--Gleason--Bunce--Wright theorem to homogeneous $AW^*$-algebras of
type ${\rm I}_n$ with $3\le n<\infty$, i.e.\ to algebras of the form
$C(X,M_n(\mathbb C))$ with $X$ a Stone space. In the Jordan setting, the
natural analogue of $AW^*$-algebras is the class of $AJW$-algebras
\cite{Top,Arzikulov1998,Arzikulov1998_SibAdvMath}. A classical theorem of
Kaplansky \cite{K2} states that an $AW^*$-factor of type ${\rm I}$ is a von
Neumann algebra. This raises the question of whether every $AJW$-factor of
type ${\rm I}$ is a $JBW$-factor; an affirmative answer was announced in
\cite[Theorem~3]{Arzikulov2003}, but the proof given there is incomplete.

In this paper we study these problems for three classes of Jordan algebras:
rank-two algebras, $AJW$-factors of type ${\rm I}$, and algebras of
continuous functions with values in $B(H)_{sa}$.

\smallskip
\noindent\emph{Rank-two algebras (Section~\ref{sec:spin}).} For
$M_2(\mathbb C)$ it is known that two nonzero orthogonal projections are
complementary, so that additivity imposes no restriction beyond
$\mu(p)+\mu({\bf 1}-p)=1$ \cite{WrightWeigert}. We formulate the
consequences of this observation as theorems in several settings. We
characterize all extensions of a finitely additive probability measure from
the projections of the real Jordan matrix algebra $H_2(\mathbb R)$ to the
projections of $M_2(\mathbb C)$ (Theorem~\ref{extension of to a measure}),
and give criteria for linear extendibility in $M_2(\mathbb C)$ and
$H_2(\mathbb R)$ in terms of matrix units and quadratic operators,
respectively (Corollary~\ref{cor:two} and
Theorem~\ref{thm:jordan-functional}). For the spin factor
$H\oplus\mathbb R{\bf 1}$ associated with an arbitrary real Hilbert space
$H$, the nontrivial projections correspond to unit vectors of $H$, and
probability measures on projections correspond to odd functions on the unit
sphere $S(H)$ (Theorem~\ref{thm:spin-measures}, Corollary~\ref{cor:3.8}).
We show that the linear functionals obtained from quadratic operators
associated with minimal projections span a norm-dense subspace of the dual
(a basis if $\dim H<\infty$), and use them to characterize the measures that
extend to states (Corollaries~\ref{cor:repeat}
and~\ref{cor:spin-infinite}).

\smallskip
\noindent\emph{$AJW$-factors of type ${\rm I}$ (Section~\ref{sec:ajw}).}
The main result of this section, Theorem~\ref{1.4.10}, states that every
$AJW$-factor of type ${\rm I}$ is a $JBW$-factor of type ${\rm I}$; this is a
Jordan analogue of Kaplansky's theorem and gives a complete proof of
\cite[Theorem~3]{Arzikulov2003}. Finite and infinite rank are treated
separately. In the finite case we use the bidual and reflexivity
(Theorem~\ref{1.4.6}). In the infinite case we embed the factor into the
$JBW$-factor $zB^{**}$, where $z$ is the common central support of the
minimal projections, identify $zB^{**}$ with $B(H_{\mathbb F})_{sa}$,
$\mathbb F\in\{\mathbb R,\mathbb C,\mathbb H\}$, and show that the embedding
is surjective. As consequences, the type ${\rm I}_n$ of an $AJW$-factor is
uniquely determined also for infinite $n$ (Remark~\ref{rem:type-unique}), and
the space of normal linear functionals is the norm-closed linear span of the
normal states associated with minimal projections
(Corollary~\ref{1.4.12}).

\smallskip
\noindent\emph{Extension of measures to states
(Section~\ref{sec:measures}).} Combining Theorem~\ref{1.4.10} with the
results of Bunce and Wright, we obtain that on an $AJW$-factor of type
${\rm I}_n$, $n\neq2$, every probability measure on projections extends
uniquely to a state (Theorem~\ref{1.12.4}). We then consider the algebra
$C(X,B(H)_{sa})$, where $X$ is an extremally disconnected compact Hausdorff
space and $H$ is a real, complex or quaternionic Hilbert space with
$\dim H\ge3$, and prove that every finitely additive probability measure on
its projections extends uniquely to a state (Theorem~\ref{1.12.5}). The key
step is a Lipschitz-type estimate showing that such measures are uniformly
norm continuous on projections (Proposition~\ref{p:continuity}); its proof
adapts the isoclinic-projection method of \cite[Proposition~3.5]{EPV} and
uses Gleason's theorem for $H_3(\mathbb R)$ explicitly. In the complex case
with $\dim H<\infty$, this algebra is a homogeneous $AW^*$-algebra of type
${\rm I}_n$, and the result is contained in \cite{Hamhalter}; the complex
case for arbitrary $H$ was stated in \cite[Lemma~1.2]{AA2014}. Our proof
covers all three cases $\mathbb F=\mathbb R,\mathbb C,\mathbb H$
simultaneously. In the real and quaternionic cases, $C(X,B(H)_{sa})$ is
neither the self-adjoint part of a $C^*$-algebra nor a $JBW$-algebra, so
the results cited above do not apply.

\smallskip
The paper is organized as follows. Section~\ref{sec:preliminaries} recalls
the necessary definitions and structural results. Section~\ref{sec:spin}
treats measures and linear functionals on rank-two matrix algebras and spin
factors. Section~\ref{sec:ajw} is devoted to minimal projections, the
structure of $AJW$-factors of type ${\rm I}$, and normal linear functionals.
Section~\ref{sec:measures} deals with extensions of probability measures to
states. Throughout the paper, $P(A)$ denotes the set of projections of an
algebra $A$, and $U_a$ denotes the quadratic operator associated with $a$.

\section{Preliminaries}\label{sec:preliminaries}

The terminology and results in this section are taken from \cite{HOS,SAKhCh}.
Let $\mathbb{F}$ be a field of characteristic different
from $2$. A vector space $J$ over $\mathbb{F}$,
equipped with a bilinear multiplication
$\circ:J\times J\to J$, is called a
\emph{Jordan algebra} if the following identities
hold for all $a,b\in J$:
$a\circ b=b\circ a,$
and
$(a^2\circ b)\circ a=a^2\circ(b\circ a),$
where $a^2=a\circ a$.
The second identity is called the
\emph{Jordan identity}.

A Jordan algebra $J$ is called \emph{unital}
if there exists an element $1\in J$ such that
$1\circ a=a\circ 1=a \quad\text{for every }a\in J.$

Let $J$ be a Jordan algebra with Jordan product
$\circ$. For each $a\in J$, let $L_a:J\to J$
denote the multiplication operator defined by
$L_a(x)=a\circ x,\quad x\in J.$
Two elements $a,b\in J$ are said to
\emph{operator-commute} if their multiplication
operators commute, that is,
$L_aL_b=L_bL_a.$
Equivalently,
$a\circ(b\circ x)=b\circ(a\circ x) \quad\text{for every }x\in J.$

A Jordan subalgebra $B$ of a Jordan algebra $A$
is called \emph{strongly associative} if
$L_aL_b=L_bL_a \quad\text{for all }a,b\in B,$
where $L_a$ and $L_b$ are the multiplication
operators on $A$.

A subset $M$ of $A$ is called \emph{compatible}
if the Jordan subalgebra $J(M)$ generated by
$M$ is strongly associative. In particular,
two elements $a,b\in A$ are called compatible
if the subalgebra $J(a,b)$ is strongly
associative. The compatibility of elements $a,b\in A$ is denoted by
$a\leftrightarrow b$.

A real Jordan algebra $A$ is called
\emph{formally real} if
$a_1^2+\cdots+a_n^2=0$
implies
$a_1=\cdots=a_n=0$
for every finite family
$a_1,\ldots,a_n\in A$.

An isomorphism $\phi:A\to B$ between normed Jordan algebras is
\emph{isometric} if $\|\phi(a)\|=\|a\|$ for every $a\in A$.

Recall that a Jordan algebra
$\mathcal{J}$ endowed with a complete norm satisfying $\Vert a \cdot b\Vert \leq \Vert a\Vert\Vert b\Vert$,
$a$, $b\in \mathcal{J}$ is called a Jordan Banach algebra. A JB-algebra (\cite{HOS}) is a real Jordan Banach algebra $\mathcal{J}$ whose
norm satisfies the following two geometric axioms:
(1) $\Vert a^2\Vert=\Vert a\Vert^2$, for all $a\in\mathcal{J}$; (2) $\Vert a^2\Vert\leq \Vert a^2+b^2\Vert$, for all $a$, $b\in\mathcal{J}$.

Let $A$ be a unital JB-algebra. For each
$a\in A$, denote by $C(a)$ the norm-closed
Jordan subalgebra generated by $a$ and
the identity element $1$.

\begin{theorem} \label{0.2.3}
Let $A$ be a unital JB-algebra, and let
$A_0$ be a norm-closed associative unital
Jordan subalgebra of $A$, containing the
identity of $A$. Then $A_0$ is isometrically
isomorphic to the real Jordan algebra
$C(X)$ of all continuous real-valued
functions on a compact Hausdorff space $X$.

In particular, this conclusion holds
for $A_0=C(a)$, where $a\in A$.
(see \cite[Theorem 3.3.4]{HOS})
\end{theorem}

For each $a\in A$, the quadratic operator
$U_a:A\to A$ is defined by
$U_a(x)=2a\circ(a\circ x)-a^2\circ x, \quad x\in A.$

Let $A$ be a unital JB-algebra. Its positive
cone is defined by
$A_+=\{a^2:a\in A\}.$
The order relation on $A$ is given by
$a\leq b \quad\Longleftrightarrow\quad b-a\in A_+.$

An element $e\in A$ is called a
\emph{projection} if $e^2=e$.
We denote by $P(A)$ the set of all
projections in $A$.

\begin{proposition} \label{0.2.5}
Let $e$ be a projection in a JB-algebra $A$. Then:
\begin{enumerate}
\item[(a)] $U_e(A)$ is a JB-algebra;
\item[(b)] if $x\in A_+$ and $U_e(x)=0$, then $x\circ e=0$;
\item[(c)] for all $x,y\in A_+$, the following are equivalent:
$U_x(y)=0,\quad U_y(x)=0,\quad x\circ y=0;$
\item[(d)] for every projection $f\in A$,
$e\leq f\quad  \Longleftrightarrow\quad e\circ f=e.$
\end{enumerate}
\end{proposition}

Let $A$ be a JB-algebra. A nonzero projection $q\in A$ is called
\emph{minimal} if there is no nonzero projection $p\in A$ with
$0<p<q$.
A state $\phi\in A^*$ is \emph{normal} if, whenever an increasing
net $(x_\alpha)$ has a supremum $x=\sup_\alpha x_\alpha$ in $A$,
$\phi(x)=\sup_\alpha\phi(x_\alpha).$
An operator $T:A\to A$ is normal if it preserves all such existing
suprema: $T(x)=\sup_\alpha T(x_\alpha)$.

The algebra $A$ is said to have a \emph{separating family of normal
states} if, for each nonzero $x\in A$, there is a normal state
$\rho$ satisfying $\rho(x^2)>0$.
A JB-algebra $A$ is \emph{monotone complete} if every bounded above
increasing net in $A$ has a supremum in $A$. A \emph{JBW-algebra} is
a monotone-complete JB-algebra with a separating family of normal
states. For a JBW-algebra $A$,
write $P(A)$ for its set of projections and $Z(A)$ for its center.
The following theorems are taken from \cite{HOS}.

\begin{theorem} \label{0.2.6}
A JB-algebra $A$ is a JBW-algebra if and only if it is the dual of a
Banach space. In that case its predual is unique and can be identified
with the space $N$ of all normal bounded linear functionals on $A$,
under the canonical duality between $A$ and $N\subseteq A^*$.
\end{theorem}

\begin{theorem}\label{0.2.8}
Let $A$ be a JB-algebra. Then its bidual $A^{**}$ admits a
JBW-algebra structure extending the Jordan product on $A$. This
extension is separately weak-$*$ continuous. Furthermore, the
canonical weak-$*$ continuous extension to $A^{**}$ of each
functional in $A^*$ is normal.
\end{theorem}

\section{Measures and Linear Functionals on matrix Jordan algebras and Spin Factors}\label{sec:spin}

Let $A$ be an associative matrix algebra or a Jordan matrix algebra, and let $P(A)$ denote the set of all projections in $A$ (elements satisfying $p^*=p$ and $p^2=p$). A \emph{probability measure} is a function
$\mu:P(A)\longrightarrow \mathbb{R}_+\cup\{0\}$
for which $\mu(0)=0$, $\mu(1)=1$, and the additivity property
$\mu(p+q)=\mu(p)+\mu(q)$
holds for any mutually orthogonal projections $p,q\in P(A)$ \cite{BunceHamhalter,Matveichuk}.

\begin{remark}\label{rem:rank-two}
It is well known that Gleason's theorem \cite{Gleason} holds only for Hilbert
spaces of dimension at least three. For $M_2(\mathbb C)$, i.e.\ for a
two-dimensional Hilbert space, two nonzero orthogonal projections are
necessarily complementary, so the additivity of a probability measure imposes
no restriction beyond $\mu(p)+\mu({\bf 1}-p)=1$; this observation is recorded
in the literature on Gleason-type theorems (see, e.g.,
\cite[Sections~2.2 and~3.3, Eqs.~(28)--(29)]{WrightWeigert}). In the language
of Jordan algebras, this phenomenon reflects the exceptional role of type
${\rm I}_2$ in the extension results of Bunce and Wright \cite{BunceWright1985,BunceWright1989},
which assume the absence of a type ${\rm I}_2$ direct summand.

In this section we formulate and prove the corresponding statements as
theorems in the following settings: for the extension of measures from
$P(H_2(\mathbb R))$ to $P(M_2(\mathbb C))$ (Theorem~\ref{extension of to a measure}), for
arbitrary spin factors $H\oplus\mathbb R{\bf 1}$ (Theorem~\ref{thm:spin-measures}),
where probability measures are described by odd functions on the unit sphere
$S(H)$ (Corollary~\ref{cor:3.8}), and for criteria of linear extendibility in
terms of quadratic operators associated with minimal projections
(Corollaries~\ref{cor:repeat} and~\ref{cor:spin-infinite}).
\end{remark}

Let $q$ be a minimal projection in the associative algebra $M_n(\C)$, that is, $q^*=q$, $q^2=q$, and for every $a\in M_n(\C)$ there exists $\lambda\in\C$ such that $qaq=\lambda q$. Define the mapping $\varphi_q : M_n(\C)\to\C$ by
$\varphi_q(a)=\lambda,\quad qaq=\lambda q.$
Then $\varphi_q$ is a linear functional, i.e., $\varphi_q\in M_n(\C)^*$. Take a maximal family $\{q_1,q_2,\ldots,q_n\}$ of pairwise orthogonal minimal projections in $M_n(\C)$. The corresponding functionals $\varphi_{q_1},\varphi_{q_2},\ldots,\varphi_{q_n}$ form a linearly independent system.

It is known that, for all $i,j=1,\ldots,n$ and $a\in M_n(\C)$, there exists $\lambda_{ij}\in\C$ such that
$q_i a q_j=\lambda_{ij} q_{ij},$
where $q_{ij}$ belongs to the system of matrix units $\{q_{ij}\}_{i,j=1}^n$ constructed from $\{q_1,q_2,\ldots,q_n\}$. Put
$\varphi_{q_iq_j}(a)=\lambda_{ij}.$
Then $\varphi_{q_iq_j}$ is a linear functional on $M_n(\C)$, and the system
\[\{\varphi_{q_i}:1\leq i\leq n\}\cup\{\varphi_{q_iq_j}:1\leq i,j\leq n,\ i\ne j\}\]
is linearly independent in $M_n(\C)^*$. More generally, we have the following theorem.

\begin{lemma}\label{thm:basis}
The system of linear functionals
$\{\varphi_{q_i}\}_{i=1}^n\cup\{\varphi_{q_iq_j}\}_{i,j=1,i\neq j}^n$
is a basis of the dual vector space $M_n(\C)^*$ of the algebra $M_n(\C)$.
\end{lemma}

\begin{proof}
It is known that $\dim M_n(\C)^*=n^2$. The stated system also contains $n^2$ elements and forms a linearly independent system in $M_n(\C)^*$. Consequently, it is a basis of this vector space.
\end{proof}

It is known that, when $n=2$, not every measure defined on the projections of $M_2(\C)$ extends to a linear functional on $M_2(\C)$. A measure $\mu$ defined on the set $P$ of all projections of $M_2(\C)$ is said to extend to a linear functional $\varphi$ on $M_2(\C)$ if $\mu=\varphi|_P$. The following result gives a necessary and sufficient condition for this extension.

\begin{corollary}\label{cor:two}
A measure $\mu$ defined on the set $P$ of all projections of $M_2(\C)$ extends to a linear functional if and only if there exist complex numbers $\mu_{ij}$, $i,j=1,2$, such that, for every $p\in P$,
\[
\mu(p)=\sum_{i,j=1}^{2}\lambda_{ij}\mu_{ij},\qquad
\lambda_{ij}q_{ij}=q_ipq_j,\quad i,j=1,2.
\]
\end{corollary}

Let $M_2(\mathbb{R})$ (respectively, $M_2(\C)$) be the associative algebra of all $2\times2$ matrices over $\mathbb{R}$ (respectively, $\C$), and let $H_2(\mathbb{R})$ denote the Jordan algebra of all $2\times2$ Hermitian matrices over $\mathbb{R}$ \cite{Ayupov}.

\begin{theorem}  \label{extension of to a measure}
Let $\mu$ be a finitely additive probability
measure defined on the set of all projections
of the Jordan matrix algebra $H_2(\mathbb{R})$,
and let $\overline{\mu}$ be an extension of
$\mu$ to a measure on the projections of
$M_2(\mathbb{C})$.

Then there exists a family
$\{t_p : p \in P(M_2(\mathbb{C})) \setminus P(H_2(\mathbb{R}))\}$
of real numbers satisfying
$0\leq t_p\leq 1,\quad t_{1-p}=1-t_p,$
such that
$\overline{\mu}(p)=t_p,\quad \overline{\mu}(1-p)=1-t_p$
for every projection
$p\in P(M_2(\mathbb{C}))
       \setminus P(H_2(\mathbb{R}))$.

Conversely, for any family
$\{t_p : p \in P(M_2(\mathbb{C})) \setminus P(H_2(\mathbb{R}))\}$
of real numbers satisfying
$0\leq t_p\leq 1,\quad t_{1-p}=1-t_p,$
the mapping $\overline{\mu}$ defined by
\[
\overline{\mu}(p)=
\begin{cases}
\mu(p), & p\in P(H_2(\mathbb{R})),\\
t_p, & p\in P(M_2(\mathbb{C}))
          \setminus P(H_2(\mathbb{R}))
\end{cases}
\]
is a finitely additive probability measure
on the projections of $M_2(\mathbb{C})$
extending $\mu$.
\end{theorem}

\begin{proof}
Let $\overline{\mu}$ be an extension of
$\mu$ to a measure on the projections of
$M_2(\mathbb{C})$.

Since $\overline{\mu}$ coincides with $\mu$
on the projections of $H_2(\mathbb{R})$,
we have
$\overline{\mu}(1)=\mu(1)=1.$

Let
$p\in P(M_2(\mathbb{C})) \setminus P(H_2(\mathbb{R})).$
Put
$t_p=\overline{\mu}(p).$
Since $\overline{\mu}$ is a probability
measure, we have
$0\leq t_p\leq 1.$

Moreover,
$1-p\in P(M_2(\mathbb{C})) \setminus P(H_2(\mathbb{R})).$
By the additivity of $\overline{\mu}$,
$\overline{\mu}(p)+\overline{\mu}(1-p) =\overline{\mu}(1)=1.$
Consequently,
$t_{1-p}=1-t_p.$
This proves the first assertion.

Conversely, let
$\{t_p : p\in P(M_2(\mathbb{C})) \setminus P(H_2(\mathbb{R}))\}$
be a family of real numbers satisfying
$0\leq t_p\leq 1,\quad t_{1-p}=1-t_p.$

Define a mapping $\overline{\mu}$ on
$P(M_2(\mathbb{C}))$ by
\[
\overline{\mu}(p)=
\begin{cases}
\mu(p), & p\in P(H_2(\mathbb{R})),\\
t_p, & p\in P(M_2(\mathbb{C}))
          \setminus P(H_2(\mathbb{R})).
\end{cases}
\]

Clearly,
$\overline{\mu}(0)=0,\quad \overline{\mu}(1)=1,\quad \overline{\mu}(p)\geq 0$
for every $p\in P(M_2(\mathbb{C}))$.

Let $p,q$ be two nonzero mutually
orthogonal projections in $M_2(\mathbb{C})$.
Since both projections are of rank one,
we have
$p+q=1,\quad q=1-p.$

If $p\in P(H_2(\mathbb{R}))$, then
$q\in P(H_2(\mathbb{R}))$, and hence
$\overline{\mu}(p)+\overline{\mu}(q) =\mu(p)+\mu(q) =\mu(1)=1.$

If $p\notin P(H_2(\mathbb{R}))$, then
$q\notin P(H_2(\mathbb{R}))$, and by the
assumption on the family $\{t_p\}$,
$\overline{\mu}(p)+\overline{\mu}(q) =t_p+t_{1-p}=1.$

Thus, in both cases,
$\overline{\mu}(p)+\overline{\mu}(q) =\overline{\mu}(p+q).$

Since every mutually orthogonal family
of nonzero projections in $M_2(\mathbb{C})$
contains at most two elements,
$\overline{\mu}$ is a finitely additive
probability measure on $P(M_2(\mathbb{C}))$.

By construction, $\overline{\mu}$ coincides
with $\mu$ on $P(H_2(\mathbb{R}))$.
Therefore, $\overline{\mu}$ is an extension
of $\mu$ to the projections of
$M_2(\mathbb{C})$.
\end{proof}

\begin{example} \label{1.12.2}
Let $A$ be a spin factor. Define a measure $\mu$ on the set $P(A)$ of all projections of $A$ with the properties $\mu(0)=0$, $\mu(1)=1$  and $(\forall p\in P(A))\ \mu(p)+\mu(p^\perp)=1$. The failure of linear extendibility of $\mu$ follows from the disconnectedness of the set of its values on minimal projections.

For example, consider the Jordan algebra $H_2({\bf R})$. Consider the elements
$$ e_1=\begin{pmatrix}1&0\\0&0\end{pmatrix}, e_2=\begin{pmatrix}0&0\\0&1\end{pmatrix}, $$
$$ e_3=\begin{pmatrix}1/2&1/2\\1/2&1/2\end{pmatrix}, e_4=\begin{pmatrix}1/2&-1/2\\-1/2&1/2\end{pmatrix}, $$
$$ f_1=\begin{pmatrix}1/4&\sqrt{3}/4\\\sqrt{3}/4&3/4\end{pmatrix}, f_2=\begin{pmatrix}3/4&-\sqrt{3}/4\\-\sqrt{3}/4&1/4\end{pmatrix}, $$
$$ f_3=\begin{pmatrix}1/4&-\sqrt{3}/4\\-\sqrt{3}/4&3/4\end{pmatrix}, f_4=\begin{pmatrix}3/4&\sqrt{3}/4\\\sqrt{3}/4&1/4\end{pmatrix}. $$

Direct verification shows that they are projections and $(\forall i)\ U_{e_i}(H_2({\bf R}))={\bf R}e_i$, $U_{f_i}(H_2({\bf R}))={\bf R}f_i$. Thus, by the preceding observations, these projections are minimal, and $e_1+e_2=e_3+e_4=f_1+f_2=f_3+f_4=1$. Since $e_3-e_4=\begin{pmatrix}0&1\\1&0\end{pmatrix}$, the linear span of the projections $e_1,\dots,e_4$ coincides with $H_2({\bf R})$. Similarly, since $f_{34}=f_4-f_3=\begin{pmatrix}1/2&\sqrt{3}/2\\\sqrt{3}/2&-1/2\end{pmatrix}$, $e_1=f_2+1/2 f_{34}$, $e_2=f_1-1/2 f_{34}$, and $\begin{pmatrix}0&1\\1&0\end{pmatrix}=2/\sqrt{3}(f_1-f_3)$, the linear span of $f_1,\dots,f_4$ also coincides with $H_2({\bf R})$.

Suppose the measure $\mu$ takes the following values on the projections $e_1,\dots,e_4$, $f_1,\dots,f_4$: $\mu(e_1)=1$, $\mu(e_2)=0$, $\mu(e_3)=1$, $\mu(e_4)=0$, $\mu(f_1)=1$, $\mu(f_2)=0$, $\mu(f_3)=1$, $\mu(f_4)=0$. The values assigned to these eight projections can indeed be extended to all elements of $P(H_2({\bf R}))$. Indeed, every nonzero projection different from $1$ in $H_2({\bf R})$ is minimal, and its only nonzero orthogonal complement is $1-p$. Thus, we can assign to each pair $\{p,1-p\}$ the values $0$ and $1$, respectively, preserving the prescribed values on the eight projections. Together with $\mu(0)=0$ and $\mu(1)=1$, this defines a probability measure on $P(H_2({\bf R}))$.

Suppose now that there exists a state $\rho$ on $H_2({\bf R})$ whose restriction to $P(H_2({\bf R}))$ coincides with $\mu$. Then, since $\begin{pmatrix}0&1\\1&0\end{pmatrix}=2/\sqrt{3}(f_1-f_3)=e_3-e_4$, the linearity of $\rho$ gives two different values:
$$ \rho\left(\begin{pmatrix}0&1\\1&0\end{pmatrix}\right)=\rho(e_3-e_4)=\rho(e_3)-\rho(e_4)=1, $$
$$ \rho\left(\begin{pmatrix}0&1\\1&0\end{pmatrix}\right)=\rho(2/\sqrt{3}(f_1-f_3))=2/\sqrt{3}(\rho(f_1)-\rho(f_3))=0, $$
which is a contradiction. Therefore, there is no state on $H_2({\bf R})$ whose restriction to $P(H_2({\bf R}))$ coincides with the measure $\mu$.
\end{example}

Let
\[
 e_1=\begin{pmatrix}1&0\\0&0\end{pmatrix},\quad
 e_2=\begin{pmatrix}0&0\\0&1\end{pmatrix},\quad
 f_1=\begin{pmatrix}\frac12&\frac12\\\frac12&\frac12\end{pmatrix},\quad
 f_2=\begin{pmatrix}\frac12&-\frac12\\-\frac12&\frac12\end{pmatrix}
\]
be minimal projections. In $H_2(\mathbb{R})$, the operators
\[
U_{e_i}(a)=2e_i(e_i a)-e_i^2a,\qquad U_{f_i}(a)=2f_i(f_i a)-f_i^2a,\qquad a\in H_2(\mathbb{R}),
\]
give rise to linear functionals.
Specifically, if $U_{f_i}(a)=\lambda_a^i f_i$, define
$\varphi_i(a)=\lambda_a^i$, and if
$U_{e_i}(a)=\nu_a^i e_i$, define
$\psi_i(a)=\nu_a^i$ ($i=1,2$).
The maps $\psi_1,\psi_2,\varphi_1$ defined on
$H_2(\mathbb R)$ are linearly independent linear
functionals.
Define linear functionals
$\mu_1:\mathbb Re_1\to\mathbb R$,
$\mu_2:\mathbb Re_2\to\mathbb R$, and
$\mu_3:\mathbb Rf_1\to\mathbb R$ by
$\mu_1(te_1)=t,\quad \mu_2(te_2)=t,\quad \mu_3(tf_1)=t,\quad t\in\mathbb R.$
Then, for every projection $p\in H_2(\mathbb R)$,
\[
\mu_1(U_{e_1}(p))=\nu_p^1,\qquad \mu_2(U_{e_2}(p))=\nu_p^2,\qquad \mu_3(U_{f_1}(p))=\lambda_p^1.
\]
This gives the following characterization.

\begin{theorem}\label{thm:jordan-functional}
A necessary and sufficient condition for a probability measure $\mu$ defined on the projections of the Jordan algebra $H_2(\mathbb{R})$ to extend to a linear functional on $H_2(\mathbb{R})$ is the existence of real numbers $\lambda_1,\lambda_2,\lambda_3$ such that $\lambda_1+\lambda_2+\lambda_3=1$ and, for every projection $p\in H_2(\mathbb{R})$,
\[
\mu(p)=\lambda_1\mu_1(U_{e_1}(p))+\lambda_2\mu_2(U_{e_2}(p)) +\lambda_3\mu_3(U_{f_1}(p)).
\]
\end{theorem}

The following theorem is proved by the same argument as Theorem~\ref{extension of to a measure}.

\begin{theorem}\label{thm:M2-measures}
Let $\mu$ be a finitely additive probability
measure defined on the set of all projections
of the associative matrix algebra $M_2(\mathbb{C})$.

Then there exists a family
$\{t_p : p \in P(M_2(\mathbb{C}))\}$
of real numbers satisfying
$t_0=0,\quad 0\leq t_p\leq 1,\quad t_{1-p}=1-t_p,$
such that
$\mu(p)=t_p,\quad \mu(1-p)=1-t_p$
for every projection
$p\in P(M_2(\mathbb{C}))$.

Conversely, for any family
$\{t_p : p \in P(M_2(\mathbb{C}))\}$
of real numbers satisfying
$t_0=0,\quad 0\leq t_p\leq 1,\quad t_{1-p}=1-t_p,$
the mapping $\mu$ defined by
$\mu(p)=t_p,\quad p\in P(M_2(\mathbb{C})),$
is a finitely additive probability measure
on the projections of $M_2(\mathbb{C})$.
\end{theorem}

Let $H$ be a nonzero real Hilbert space equipped with
an inner product $\langle \cdot,\cdot\rangle$.
Thus $\langle x,y\rangle\in\mathbb R$,
$\langle x,y\rangle=\langle y,x\rangle$,
\[
\langle x_1+x_2,y\rangle
=\langle x_1,y\rangle+\langle x_2,y\rangle,
\qquad
\alpha\langle x,y\rangle
=\langle\alpha x,y\rangle,
\]
where $x_1,x_2,x,y\in H$ and
$\alpha\in\mathbb R$.

We now construct the real vector space
$H\oplus\mathbb{R}{\bf 1}$,
which is a direct sum of $H$ and a
one-dimensional space $\mathbb R\text{\bf 1}$
with basis $\text{\bf 1}$.

We define a product in $H\oplus\mathbb{R}{\bf 1}$ by
$(\alpha\text{\bf 1}+x)\cdot (\beta\text{\bf 1}+y) = (\alpha\beta+\langle x,y\rangle)\text{\bf 1} +(\beta x+\alpha y)$
for $\alpha,\beta\in\mathbb R$ and $x,y\in H$.

Then $H\oplus\mathbb{R}{\bf 1}$ is a Jordan algebra.
Equipped with the norm
$\|\alpha\text{\bf 1}+x\| =|\alpha|+\|x\|,$
$H\oplus\mathbb{R}{\bf 1}$ is a JB-algebra, called
the spin factor associated with the real
Hilbert space $H$
(cf. \cite[Chapter I, \S 4]{Jacobson1968}
for the algebraic construction).

Let $\{\xi_i:i\in I\}$ be an orthonormal
basis of $H$, i.e.,
$\langle\xi_i,\xi_j\rangle=\delta_{ij}, \quad i,j\in I,$
where $I$ is an index set.

Put
$s_0=\text{\bf 1},\quad s_i=0\cdot\text{\bf 1}+\xi_i,\quad i\in I.$

Then
$\mathcal V=\{s_0\}\cup\{s_i:i\in I\}$
is a linearly independent subset of
$H\oplus\mathbb{R}{\bf 1}$ whose linear span
is norm-dense in $H\oplus\mathbb{R}{\bf 1}$,
and
$s_0\cdot s_0=s_0,\quad s_i\cdot s_i=s_0,\quad s_i\cdot s_j=0\quad(i\neq j),$
$s_k\cdot s_0=s_k,\quad k\in I,$
i.e., $\{s_i:i\in I\}$ is a spin system.

Put
\[
1=s_0,\qquad
q_i=\left(\frac{1+s_i}{2}\right)^2
=\frac{1+2s_i+s_i^2}{4}
=\frac{2(1+s_i)}{4}
=\frac{1+s_i}{2},
\qquad i\in I.
\]

Fix an index $i_0\in I$ and put
$p=1-q_{i_0}=\frac{1-s_{i_0}}{2}.$

Then $p$ and $q_i$, $i\in I$, are minimal
projections in $H\oplus\mathbb{R}{\bf 1}$.

Let $\varphi$ and $\varphi_i$, $i\in I$,
be states on $H\oplus\mathbb{R}{\bf 1}$ such that
$\varphi(p)=1,\quad \varphi_i(q_i)=1,\quad i\in I.$

Consider the family
$\left\{ \varphi\circ U_p \right\} \cup \left\{ \varphi_i\circ U_{q_i}:i\in I \right\}.$

We show that this family is linearly
independent.

Let
$\varphi_p=\varphi\circ U_p,\quad \varphi_{q_i}=\varphi_i\circ U_{q_i}, \quad i\in I.$

Recall that the quadratic operator $U_a$
is defined by
$U_a(b)=2a(ab)-a^2b, \quad a,b\in H\oplus\mathbb{R}{\bf 1}.$

For every element
$a=\alpha 1+x\in H\oplus\mathbb{R}{\bf 1}$,
we have
$U_p(a) = (\alpha-\langle x,\xi_{i_0}\rangle)p$
and
$U_{q_i}(a) = (\alpha+\langle x,\xi_i\rangle)q_i, \quad i\in I.$

Since $\varphi(p)=1$ and
$\varphi_i(q_i)=1$, $i\in I$, it follows that
$\varphi_p(a) = \alpha-\langle x,\xi_{i_0}\rangle$
and
$\varphi_{q_i}(a) = \alpha+\langle x,\xi_i\rangle, \quad i\in I.$

In particular,
$\varphi_p(1)=1,\quad \varphi_{q_i}(1)=1,\quad i\in I,$
and
\[
\varphi_p(s_j)=-\delta_{i_0j}, \qquad \varphi_{q_i}(s_j)=\delta_{ij}, \quad i,j\in I.
\]

Suppose that
$\lambda\varphi_p+ \sum_{i\in F}\lambda_i\varphi_{q_i}=0,$
where $F$ is a finite subset of $I$ and
$\lambda,\lambda_i\in\mathbb R$.

Without loss of generality, we may assume
that $i_0\in F$, by putting
$\lambda_{i_0}=0$ if necessary.

Then
$\lambda\varphi_p(s_j)+ \sum_{i\in F}\lambda_i\varphi_{q_i}(s_j) =0,\quad j\in I.$

Consequently,
$-\lambda+\lambda_{i_0}=0, \quad \lambda_j=0,\quad j\in F\setminus\{i_0\}.$

Also,
$\lambda\varphi_p(1)+ \sum_{i\in F}\lambda_i\varphi_{q_i}(1)=0,$
i.e.,
$\lambda+\sum_{i\in F}\lambda_i=0.$

Hence
$\lambda+\lambda_{i_0}=0.$

Combining this equality with
$\lambda_{i_0}=\lambda$, we obtain
$\lambda=0,\quad \lambda_i=0,\quad i\in F.$

So the family
$\{\varphi_p\}\cup \{\varphi_{q_i}:i\in I\}$
of linear functionals is linearly independent.

Moreover, let
$\eta\in (H\oplus\mathbb{R}{\bf 1})^*$.
By the Riesz representation theorem, there
exist $\gamma\in\mathbb R$ and $h\in H$
such that
$\eta(\alpha 1+x) = \gamma\alpha+\langle x,h\rangle, \quad \alpha\in\mathbb R,\quad x\in H.$

Put
$\psi_0=\frac{\varphi_p+\varphi_{q_{i_0}}}{2}.$

Then
$\psi_0(\alpha 1+x)=\alpha.$

Furthermore, for every $i\in I$, put
$\psi_i=\varphi_{q_i}-\psi_0.$

Then
$\psi_i(\alpha 1+x)=\langle x,\xi_i\rangle.$

Since $\{\xi_i:i\in I\}$ is an orthonormal
basis of $H$, we have
$h=\sum_{i\in I}\langle h,\xi_i\rangle\xi_i,$
where the sum converges in the norm of $H$.

Consequently,
$\eta = \gamma\psi_0+ \sum_{i\in I}\langle h,\xi_i\rangle\psi_i,$
where the sum converges in the norm of
$ (H\oplus\mathbb{R}{\bf 1})^*$.

Therefore,
\[
\overline{
\operatorname{span}_{\mathbb R}
\left(
\{\varphi_p\}\cup
\{\varphi_{q_i}:i\in I\}
\right)
}^{\|\cdot\|}
=
 (H\oplus\mathbb{R}{\bf 1})^*.
\]

Thus, the family
$\{\varphi_p\}\cup \{\varphi_{q_i}:i\in I\}$
is a linearly independent family of
continuous linear functionals whose linear
span is norm-dense in
$(H\oplus\mathbb{R}{\bf 1})^*$.

In particular, if $\dim H=n<\infty$, then
this family consists of $n+1$ linearly
independent functionals and forms a basis
of $(H\oplus\mathbb{R}{\bf 1})^*$.

\begin{theorem}\label{thm:spin-measures}
Let $H$ be a real Hilbert space and let
$H\oplus\mathbb{R}{\bf 1}$ be the spin factor
associated with $H$.

Let $\mu$ be a finitely additive probability
measure defined on the set of all projections
of the Jordan algebra $H\oplus\mathbb{R}{\bf 1}$.

Then there exists a family
$\{t_p : p \in P(H\oplus\mathbb{R}{\bf 1})\}$
of real numbers satisfying
$t_0=0,\quad 0\leq t_p\leq 1,\quad t_{{\bf 1}-p}=1-t_p,$
such that
$\mu(p)=t_p,\quad \mu({\bf 1}-p)=1-t_p$
for every projection
$p\in P(H\oplus\mathbb{R}{\bf 1})$.

Conversely, for any family
$\{t_p : p \in P(H\oplus\mathbb{R}{\bf 1})\}$
of real numbers satisfying
$t_0=0,\quad 0\leq t_p\leq 1,\quad t_{{\bf 1}-p}=1-t_p,$
the mapping $\mu$ defined by
$\mu(p)=t_p,\quad p\in P(H\oplus\mathbb{R}{\bf 1}),$
is a finitely additive probability measure
on the projections of
$H\oplus\mathbb{R}{\bf 1}$.
\end{theorem}

\begin{proof}
Put $A=H\oplus\mathbb{R}{\bf 1}$.

First, we show that every projection in $A$
different from $0$ and ${\bf 1}$ is of the form
$p=\frac{{\bf 1}+u}{2}, \quad u\in H,\quad \|u\|=1.$

Indeed, let $p=x+\alpha{\bf 1}\in P(A)$,
where $x\in H$ and $\alpha\in\mathbb R$.
Since $p^2=p$, we have
$2\alpha x+ (\alpha^2+\|x\|^2){\bf 1} =x+\alpha{\bf 1}.$
Consequently,
$2\alpha x=x,\quad \alpha^2+\|x\|^2=\alpha.$

If $x=0$, then $\alpha^2=\alpha$, and hence
$p=0$ or $p={\bf 1}$.

If $x\neq 0$, then
$\alpha=\frac12,\quad \|x\|=\frac12.$
Putting $u=2x$, we obtain
$p=\frac{{\bf 1}+u}{2}, \quad \|u\|=1.$

Conversely, every element of this form
is a projection. Indeed,
\[
\left(\frac{{\bf 1}+u}{2}\right)^2
=\frac{{\bf 1}+2u+\|u\|^2{\bf 1}}{4}
=\frac{{\bf 1}+u}{2}.
\]

Now let $p,q\in P(A)$ be two nonzero
mutually orthogonal projections.
Since neither of them can be equal to
${\bf 1}$, there exist $u,v\in H$ such that
$p=\frac{{\bf 1}+u}{2},\quad q=\frac{{\bf 1}+v}{2}, \quad \|u\|=\|v\|=1.$

By the orthogonality of $p$ and $q$, we have
$0=p\cdot q =\frac14\big( (1+\langle u,v\rangle){\bf 1}+u+v \big).$
Hence
$u+v=0,$
and consequently,
$q=\frac{{\bf 1}-u}{2}={\bf 1}-p.$
Thus,
$p+q={\bf 1}.$

Let $\mu$ be a finitely additive probability
measure on $P(A)$. For every $p\in P(A)$
put
$t_p=\mu(p).$

Since $\mu$ is a probability measure,
we have
$t_0=0,\quad 0\leq t_p\leq 1.$

Moreover, since $p$ and ${\bf 1}-p$ are
mutually orthogonal projections, we have
$\mu(p)+\mu({\bf 1}-p)=\mu({\bf 1})=1.$
Consequently,
$t_{{\bf 1}-p}=1-t_p.$
This proves the first assertion.

Conversely, let
$\{t_p:p\in P(A)\}$
be a family of real numbers satisfying
$t_0=0,\quad 0\leq t_p\leq 1,\quad t_{{\bf 1}-p}=1-t_p.$

Define a mapping
$\mu:P(A)\longrightarrow [0,1]$
by
$\mu(p)=t_p,\quad p\in P(A).$

Clearly,
$\mu(0)=t_0=0,\quad \mu({\bf 1})=t_{\bf 1}=1-t_0=1.$

Let $p,q\in P(A)$ be mutually orthogonal
projections.

If either $p=0$ or $q=0$, then clearly
$\mu(p+q)=\mu(p)+\mu(q).$

Suppose that both $p$ and $q$ are nonzero.
As shown above,
$p+q={\bf 1},\quad q={\bf 1}-p.$
Therefore,
\[
\begin{aligned}
\mu(p)+\mu(q)
&=t_p+t_q\\
&=t_p+t_{{\bf 1}-p}\\
&=1\\
&=\mu({\bf 1})\\
&=\mu(p+q).
\end{aligned}
\]

Thus, $\mu$ is additive on pairs of
mutually orthogonal projections.

Since every mutually orthogonal family
of nonzero projections in $A$ contains
at most two elements, $\mu$ is a finitely
additive probability measure on $P(A)$.
\end{proof}

\begin{corollary}  \label{cor:3.8}
Let $H$ be a real Hilbert space and let
$A=H\oplus\mathbb R{\bf 1}$ be the spin factor
associated with $H$.

Then there is a one-to-one correspondence
between finitely additive probability
measures on $P(A)$ and odd functions
$f:S(H)\longrightarrow [-1,1],$
where $S(H)$ is the unit sphere of $H$.

This correspondence is given by
$\mu(0)=0,\quad \mu({\bf 1})=1,$
and
\[
\mu\left(\frac{{\bf 1}+u}{2}\right)
=\frac{1+f(u)}{2},
\qquad u\in S(H).
\]
\end{corollary}

In general, not every
finitely additive probability measure
defined on the projections of
$H\oplus\mathbb{R}{\bf 1}$ extends to a
linear functional on
$H\oplus\mathbb{R}{\bf 1}$.

A measure $\mu$ on the set $P$ of all
projections of $H\oplus\mathbb{R}{\bf 1}$
is said to extend to a linear functional
$\rho$ on $H\oplus\mathbb{R}{\bf 1}$ if
$\mu=\rho|_P$.

The following results give necessary and
sufficient conditions for such an extension.

\begin{corollary}\label{cor:repeat}
Let $H$ be a real Hilbert space with
$\dim H=n<\infty$, where $n\geq 1$,
and let
$A=H\oplus\mathbb{R}{\bf 1}$ be the
spin factor associated with $H$.

A finitely additive probability measure
$\mu$ defined on the set $P$ of all
projections of $A$ extends to a linear
functional if and only if there exist
real numbers $\nu$, $\nu_i$,
$i=1,2,\dots,n$, such that
$\nu+\sum_{i=1}^{n}\nu_i=1$
and, for every $e\in P$,
\[
\mu(e)=\lambda_p(e)\nu+
\sum_{i=1}^{n}\lambda_i(e)\nu_i,
\]
where
$U_p(e)=\lambda_p(e)p,\quad U_{q_i}(e)=\lambda_i(e)q_i, \quad i=1,2,\dots,n.$

Moreover, such an extension is unique
and is a state on $A$.
\end{corollary}

\begin{proof}
Let $p=1-q_1$, and let $\varphi$ and $\varphi_i$,
$i=1,2,\dots,n$, be states on $A$
such that
$\varphi(p)=1,\quad \varphi_i(q_i)=1,\quad i=1,2,\dots,n.$

As shown above, the family
$\{\varphi\circ U_p\} \cup \{\varphi_i\circ U_{q_i}: i=1,2,\dots,n\}$
is a basis of $A^*$.

Suppose that $\mu$ extends to a linear
functional $\rho$ on $A$.

Then there exist unique real numbers
$\nu$, $\nu_i$, $i=1,2,\dots,n$,
such that
$\rho= \nu(\varphi\circ U_p) +\sum_{i=1}^{n} \nu_i(\varphi_i\circ U_{q_i}).$

Since
$U_p({\bf 1})=p,\quad U_{q_i}({\bf 1})=q_i,$
we have
\[
\begin{aligned}
1
&=\mu({\bf 1})
=\rho({\bf 1})\\
&=\nu\varphi(p)
+\sum_{i=1}^{n}\nu_i\varphi_i(q_i)\\
&=\nu+\sum_{i=1}^{n}\nu_i.
\end{aligned}
\]

Let $e\in P$. Since $p$ and $q_i$,
$i=1,2,\dots,n$, are minimal
projections, there exist real numbers
$\lambda_p(e)$ and $\lambda_i(e)$
such that
$U_p(e)=\lambda_p(e)p,\quad U_{q_i}(e)=\lambda_i(e)q_i.$

Therefore,
\[
\begin{aligned}
\mu(e)
&=\rho(e)\\
&=\nu\varphi(U_p(e))
+\sum_{i=1}^{n}
\nu_i\varphi_i(U_{q_i}(e))\\
&=\lambda_p(e)\nu+
\sum_{i=1}^{n}\lambda_i(e)\nu_i.
\end{aligned}
\]

Conversely, suppose that there exist
real numbers $\nu$, $\nu_i$,
$i=1,2,\dots,n$, satisfying the
conditions of the corollary.

Define a linear functional $\rho$ on
$A$ by
$\rho= \nu(\varphi\circ U_p) +\sum_{i=1}^{n} \nu_i(\varphi_i\circ U_{q_i}).$

Then, for every $e\in P$, we have
\[
\begin{aligned}
\rho(e)
&=\nu\varphi(U_p(e))
+\sum_{i=1}^{n}
\nu_i\varphi_i(U_{q_i}(e))\\
&=\lambda_p(e)\nu+
\sum_{i=1}^{n}\lambda_i(e)\nu_i\\
&=\mu(e).
\end{aligned}
\]

Consequently, $\rho|_P=\mu$.

Since every positive element of $A$
is a linear combination of mutually
orthogonal projections with nonnegative
coefficients, the positivity of $\mu$
implies the positivity of $\rho$.

Moreover, $\rho({\bf 1})=1$.
Hence $\rho$ is a state on $A$.

Finally, since every element of $A$
is a linear combination of projections,
the extension $\rho$ is unique.
\end{proof}

\begin{corollary}\label{cor:spin-infinite}
Let $H$ be a separable infinite-dimensional
real Hilbert space and let
$A=H\oplus\mathbb{R}{\bf 1}$ be the
spin factor associated with $H$.

Let $\{\xi_i:i\in\mathbb N\}$ be an
orthonormal basis of $H$ and put
$q_i=\frac{{\bf 1}+s_i}{2}, \quad i\in\mathbb N,\quad p={\bf 1}-q_1,$
where $s_i=0\cdot{\bf 1}+\xi_i$.

A finitely additive probability measure
$\mu$ defined on the set $P$ of all
projections of $A$ extends to a linear
functional if and only if there exists
a sequence of real numbers
$\{\nu_i\}_{i=1}^{\infty}$ satisfying
$\sum_{i=1}^{\infty}\nu_i^2\leq 1$
such that, for every $e\in P$,
\[
\begin{aligned}
\mu(e)
={}&\frac{\lambda(e)+\lambda_1(e)}{2}\\
&+\sum_{i=1}^{\infty}\nu_i
\left(
\lambda_i(e)-
\frac{\lambda(e)+\lambda_1(e)}{2}
\right),
\end{aligned}
\]
where
$U_p(e)=\lambda(e)p,\quad U_{q_i}(e)=\lambda_i(e)q_i, \quad i\in\mathbb N.$

Moreover, such an extension is unique
and is a state on $A$.
\end{corollary}

\begin{proof}
Let $\varphi$ and $\varphi_i$,
$i\in\mathbb N$, be states on $A$
such that
$\varphi(p)=1,\quad \varphi_i(q_i)=1,\quad i\in\mathbb N.$

Put
$\varphi_p=\varphi\circ U_p,\quad \varphi_{q_i}=\varphi_i\circ U_{q_i}, \quad i\in\mathbb N.$

For every $a=\alpha{\bf 1}+x\in A$,
we have
$U_p(a) =(\alpha-\langle x,\xi_1\rangle)p$
and
$U_{q_i}(a) =(\alpha+\langle x,\xi_i\rangle)q_i.$

Consequently,
$\varphi_p(a)= \alpha-\langle x,\xi_1\rangle$
and
$\varphi_{q_i}(a)= \alpha+\langle x,\xi_i\rangle.$

Put
$\psi_0=\frac{\varphi_p+\varphi_{q_1}}{2}$
and
$\psi_i=\varphi_{q_i}-\psi_0, \quad i\in\mathbb N.$

Then
$\psi_0(a)=\alpha,\quad \psi_i(a)=\langle x,\xi_i\rangle.$

Suppose that $\mu$ extends to a linear
functional $\rho$ on $A$.

Since every positive element of $A$
is a linear combination of mutually
orthogonal projections with nonnegative
coefficients, the positivity of $\mu$
implies that $\rho$ is positive.

Moreover,
$\rho({\bf 1})=\mu({\bf 1})=1.$
Hence $\rho$ is a state on $A$.
In particular, $\rho$ is continuous
and $\|\rho\|=1$.

By the Riesz representation theorem,
there exists an element $h\in H$ such
that
$\rho(\alpha{\bf 1}+x) =\alpha+\langle x,h\rangle, \quad \alpha\in\mathbb R,\quad x\in H$.
If $h\neq0$, then $e=\frac{{\bf 1}-h/\|h\|}{2}\in P$ and
$0\le\rho(e)=\frac{1-\|h\|}{2}$; hence $\|h\|\le1$.

Put
$\nu_i=\langle h,\xi_i\rangle, \quad i\in\mathbb N.$

By Parseval's identity, we have
$\sum_{i=1}^{\infty}\nu_i^2 =\|h\|^2\leq 1.$

Moreover,
$h=\sum_{i=1}^{\infty}\nu_i\xi_i,$
where the series converges in the
norm of $H$.

Therefore, for every
$a=\alpha{\bf 1}+x\in A$, we have
\[
\begin{aligned}
\rho(a)
&=\alpha+\langle x,h\rangle\\
&=\alpha+
\sum_{i=1}^{\infty}
\nu_i\langle x,\xi_i\rangle\\
&=\psi_0(a)+
\sum_{i=1}^{\infty}\nu_i\psi_i(a).
\end{aligned}
\]

Thus,
$\rho= \psi_0+\sum_{i=1}^{\infty}\nu_i\psi_i,$
where the series converges in the
norm of $A^*$. Indeed,
for $N\in\mathbb N$ and $\|\alpha{\bf 1}+x\|=|\alpha|+\|x\|\le1$ we have
$\big|\sum_{i>N}\nu_i\psi_i(a)\big|=\big|\langle x,\sum_{i>N}\nu_i\xi_i\rangle\big|
\le\big(\sum_{i>N}\nu_i^2\big)^{1/2}$, which tends to $0$ as $N\to\infty$.

Let $e\in P$. Since
$U_p(e)=\lambda(e)p,\quad U_{q_i}(e)=\lambda_i(e)q_i,$
we have
$\varphi_p(e)=\lambda(e),\quad \varphi_{q_i}(e)=\lambda_i(e).$

Consequently,
$\psi_0(e)= \frac{\lambda(e)+\lambda_1(e)}{2}$
and
$\psi_i(e)= \lambda_i(e)- \frac{\lambda(e)+\lambda_1(e)}{2}.$

Hence
\[
\begin{aligned}
\mu(e)
&=\rho(e)\\
&=\psi_0(e)+
\sum_{i=1}^{\infty}\nu_i\psi_i(e)\\
&=\frac{\lambda(e)+\lambda_1(e)}{2}\\
&\quad+
\sum_{i=1}^{\infty}\nu_i
\left(
\lambda_i(e)-
\frac{\lambda(e)+\lambda_1(e)}{2}
\right).
\end{aligned}
\]

Conversely, suppose that there exists
a sequence of real numbers
$\{\nu_i\}_{i=1}^{\infty}$ satisfying
$\sum_{i=1}^{\infty}\nu_i^2\leq 1$
and the equality stated in the
corollary for every $e\in P$.

Since $\{\xi_i:i\in\mathbb N\}$ is
an orthonormal basis of $H$, the
series
$h=\sum_{i=1}^{\infty}\nu_i\xi_i$
converges in the norm of $H$.

Moreover,
$\|h\|^2=\sum_{i=1}^{\infty}\nu_i^2 \leq 1.$

Define a linear functional $\rho$
on $A$ by
$\rho= \psi_0+\sum_{i=1}^{\infty}\nu_i\psi_i.$

Indeed, for every
$a=\alpha{\bf 1}+x\in A$, the series
$\sum_{i=1}^{\infty}\nu_i\psi_i(a) = \sum_{i=1}^{\infty} \nu_i\langle x,\xi_i\rangle$
is absolutely convergent by the
Cauchy--Schwarz inequality.

Furthermore,
\[
\begin{aligned}
\rho(a)
&=\alpha+
\sum_{i=1}^{\infty}
\nu_i\langle x,\xi_i\rangle\\
&=\alpha+\langle x,h\rangle.
\end{aligned}
\]

Since $\|h\|\leq 1$, the functional
$\rho$ is a state on $A$.

By the assumption, for every $e\in P$,
we have
\[
\begin{aligned}
\rho(e)
={}&\frac{\lambda(e)+\lambda_1(e)}{2}\\
&+\sum_{i=1}^{\infty}\nu_i
\left(
\lambda_i(e)-
\frac{\lambda(e)+\lambda_1(e)}{2}
\right)\\
={}&\mu(e).
\end{aligned}
\]

Thus, $\rho|_P=\mu$, and hence $\rho$
is a linear extension of $\mu$.

Finally, since every element of $A$
is a linear combination of projections,
the extension $\rho$ is unique.
\end{proof}

\section{Minimal Projections and Normal Functionals on AJW-Factors of Type I}\label{sec:ajw}

Let $\mathcal{J}$ be a Jordan algebra. According to the standard notation (see \cite{Arzikulov1998, Garces2022}),
the (outer) quadratic annihilator of a subset $\mathcal{S}\subset \mathcal{J}$ is the set
$\mathcal{S}^{\perp_q}=\{a\in \mathcal{J} : U_a(\mathcal{S})=\{0\}\}$.
Let us denote $\mathcal{J}^2 :=\{a^2 : a\in\mathcal{J}\}$ for the set of all elements in $\mathcal{J}$ which are the
square of another element.
According to \cite{Ayupov2016_UzbekMathJ}, a Jordan algebra $\mathcal{J}$ such that,
for each subset $\mathcal{S}\subseteq \mathcal{J}^2$ there exists an idempotent $e\in \mathcal{J}$ (i.e. $e^2=e$) such
that $\mathcal{S}^{\perp_q}=U_e(\mathcal{J})$ is called a Baer Jordan algebra.

Following \cite{Arzikulov1998}, and consistent with the terminology of C$^*$-algebras,
Baer JB-algebras or AJW-algebras are defined as those JB-algebras which are Baer Jordan algebras.
Any AJW-algebra has a unit element $1$.
An idempotent $e$ in a JB-algebra $\mathcal{J}$ is said to be abelian if the
subalgebra $U_e(\mathcal{J})$ is associative. An element $a$ in a JB-algebra $\mathcal{J}$ is said to
be central if $(ab)c=a(bc)$ for any elements $b$ and $c$ in $\mathcal{J}$.
Let $\mathcal{J}$ be an AJW-algebra. If $e$ is an idempotent in $\mathcal{J}$,
then its central support $c(e)$ is the smallest central idempotent majorizing $e$.
We say an AJW-algebra $\mathcal{J}$ is of type I if there is an abelian idempotent $e$ in $\mathcal{J}$
such that $c(e)=1$.  We say $\mathcal{J}$ is of type I$_n$ if there is a family of cardinality $n$
$\{e_i\}$ of orthogonal abelian idempotents in $\mathcal{J}$
such that $c(e_i)=1$, for any $i$, $\sup_i e_i=1$ (cf. \cite{Arzikulov1998_SibAdvMath}).

Let $A$ be a unital Jordan algebra. For each $a\in A$,
let $L_a:A\to A$ be the multiplication operator defined
by $L_a(x)=a\circ x$ for all $x\in A$.
The \emph{center} of $A$ is defined by
$Z(A)=\{a\in A:L_aL_b=L_bL_a \text{ for every }b\in A\}.$
Equivalently,
$Z(A)=\{a\in A: a\circ(b\circ x)=b\circ(a\circ x) \text{ for all }b,x\in A\}.$

A unital JB-algebra $A$ is called a \emph{JB-factor}
if its center is trivial, that is,
$Z(A)=\mathbb{R}1.$
An $AJW$-algebra which is also a factor will be called an $AJW$-{\it factor.}
The simple matrix Jordan algebras and spin factors considered in Section~\ref{sec:spin} provide examples of $AJW$-factors of type ${\rm I}$.

Let $A$ be an $AJW$-algebra and let
$p\in P(A)$. By Proposition \ref{0.2.5}(a),
$U_p(A)$ is a $JB$-algebra.
Let $x\in U_p(A)$ and $r(x)$ be a support projection of $x$ in $A$.
We have $px=x$. So, $r(x)\leq p$.
By Proposition \ref{0.2.5} (d), $U_p(r(x))=r(x)$. Hence,
the support projection of every element of $U_p(A)$ belongs to $U_p(A)$.

Let $\{e_i\}$ be an arbitrary family of
mutually orthogonal projections in $U_p(A)$.
Then, by \cite[Theorem 2.1]{Arzikulov1998},
$\sup_i e_i\in A.$
Since $e_i\leq p$ for every $i$, it follows
from Proposition \ref{0.2.5}(d) that
$\sup_i e_i\in U_p(A).$
Therefore, the algebra $U_p(A)$ is an
$AJW$-subalgebra of $A$.

Let $A$ be an $AJW$-algebra and $q$ a minimal projection of $A$. By the previous paragraph, $U_q(A)$ is an $AJW$-algebra. Every projection $p\in U_q(A)$ satisfies either $p=q$ or $p=0$. Consequently, $U_q(A)={\bf R}q$. Note that if $U_p(A)={\bf R}p$ for some projection $p\in A$, then by part (d) of Proposition \ref{0.2.5}, $p$ is a minimal projection of $A$. By Theorem \ref{0.2.8}, in this section we may regard the $AJW$-algebra $A$ as a $JB$-subalgebra of the $JBW$-algebra $A^{**}$.

\begin{definition}
Let $B$ be a $JB$-algebra. An element $s\in B$ is a \emph{symmetry} if
$s^2=1$. Projections $p,q\in B$ are \emph{equivalent}, $p\sim q$, if there are
symmetries $s_1,\dots,s_k\in B$ with $U_{s_k}\cdots U_{s_1}p=q$; they are
\emph{exchanged by a symmetry} if this holds with $k=1$. A family $\{q_i\}$ of
projections is \emph{pairwise exchanged by symmetries} if for all $i,j$ there
is a symmetry $s_{ij}\in B$ with $U_{s_{ij}}q_i=q_j$.
\end{definition}

The projections of an $AJW$-factor of type {\rm I} form a complete lattice; in particular, its central projections form a complete Boolean algebra \cite[Corollary in 2.10]{Arzikulov1998}. Therefore the following theorem is proved as in the case of $JBW$-factors of type {\rm I} (see \cite{Top}).

\begin{theorem} \label{1.4.2.}
Let $A$ be an $AJW$-factor of type {\rm I}. Then for any pair of minimal projections $p,q\in A$ there exists a symmetry $s\in A$ such that $U_sp=q$. Moreover, for any maximal family $\{p_i\}$ of mutually orthogonal minimal projections of $A$, one has $\sup p_i=1$.
\end{theorem}

\begin{lemma} \label{1.4.3.}
Let $A$ be an $AJW$-factor of type {\rm I}. Then every minimal projection of
$A$ is a minimal projection of $A^{**}$.
\end{lemma}

\begin{proof}
Let $q$ be a minimal projection of $A$.

\textit{Step 1: $U_q(A)=\mathbb Rq$.} If $p=U_qx$ is a projection in $U_q(A)$,
then $U_qp=p$ (since $U_qU_q=U_{q^2}=U_q$), hence
$p=U_qp\le U_q1=q$; by minimality, $p\in\{0,q\}$. Since $A$ is an
$AJW$-algebra, $U_q(A)$ is an $AJW$-algebra, so every element of $U_q(A)$ is a
norm limit of finite linear combinations of its projections. Therefore
$U_q(A)=\mathbb Rq$.

\textit{Step 2: $U_q$ on $A^{**}$.} By Theorem~\ref{0.2.8}, the Jordan product
extends to $A^{**}$ and is separately weak-$*$ continuous. Hence the operator
$U_qx=2q\circ(q\circ x)-q^2\circ x$ is weak-$*$ continuous on $A^{**}$.
By \cite[Theorem 1.1.19]{HOS}, $A$ is weak-$*$ dense in $A^{**}$.

\textit{Step 3: $U_qa\in\mathbb Rq$ for every $a\in A^{**}$.} Fix
$a\in A^{**}$ and a net $\{a_\alpha\}\subset A$ converging weak-$*$ to $a$.
Then $U_qa_\alpha\to U_qa$ weak-$*$. By Step~1, for each $\alpha$ there is a
unique $\lambda_\alpha\in\mathbb R$ with
\[
U_qa_\alpha=\lambda_\alpha q .
\]
Since $q\neq0$ and $\|q\|=1$, there is a state $\rho_0\in A^*$ with
$\rho_0(q)=1$. Then
\[
\lambda_\alpha=\rho_0(U_qa_\alpha)\longrightarrow\rho_0(U_qa)=:\lambda\in\mathbb R .
\]
Now let $\rho\in A^*$ be arbitrary. Then
\[
\rho(U_qa)=\lim_\alpha\rho(U_qa_\alpha)=\lim_\alpha\lambda_\alpha\rho(q)
=\lambda\rho(q)=\rho(\lambda q).
\]
Since $A^*$ separates the points of $A^{**}$, we get $U_qa=\lambda q$.
Thus $U_q(A^{**})=\mathbb Rq$.

\textit{Step 4: minimality in $A^{**}$.} Let $p\in A^{**}$ be a projection
with $p\le q$. By part (d) of Proposition~\ref{0.2.5}, $p\circ q=p$; hence
$U_qp=2q\circ(q\circ p)-q\circ p=2p-p=p$. By Step~3, $p=\mu q$ for some
$\mu\in\mathbb R$, and $p^2=p$ gives $\mu\in\{0,1\}$, i.e. $p=0$ or $p=q$.
Hence $q$ is a minimal projection of $A^{**}$.
\end{proof}

\begin{corollary}
Let $B$ be a $JB$-factor and $q$ a projection of $B$ satisfying $U_q(B)={\bf R}q$. Then $q$ is a minimal projection of $B^{**}$.
\end{corollary}

\begin{proof}
As in the proof of Lemma \ref{1.4.3.}, one obtains $U_q(B^{**})={\bf R}q$. By Theorem \ref{0.2.8}, $B^{**}$ is an $JBW$-algebra.
Hence $q$ is a minimal projection of $B^{**}$.
\end{proof}

If, in an $AJW$-factor of type {\rm I}, every family of nonzero pairwise orthogonal projections contains at most $n$ elements, and there is such a family containing exactly $n$ elements, the factor is called an $AJW$-{\it factor of type} {\rm I}$_n$.

\begin{proposition} \label{1.4.5}
Let $A$ be an $AJW$-factor of type {\rm I}$_n$ ($n<\infty$). Then the bidual $A^{**}$ is a $JBW$-factor of type {\rm I}$_n$ with respect to the Jordan multiplication obtained by weak-$*$ continuous extension of the Jordan multiplication on $A$.
\end{proposition}

\begin{proof}
By Theorem \ref{0.2.8}, it suffices to prove that $A^{**}$ is a factor of type {\rm I}$_n$.
Let $e$ be a central projection of $A^{**}$. By Theorem \ref{1.4.2.},
there exists an orthogonal family $\{e_i\}$ of $n$ minimal projections in $A$ with $\sup e_i=1$.
By Theorem \ref{1.4.2.} the projections of $\{e_i\}$ are pairwise equivalent, moreover,
for any pair of minimal projections $p,q\in \{e_i\}$ there exists a symmetry $s\in A$ such that $U_sp=q$.
For each $i$, the product $ee_i$ is either zero or a minimal projection. Indeed, if
$ee_i\neq 0$, then $ee_i=ee_ie_i=e_iee_i=\lambda e_i$ for some number $\lambda$. Also,
$ee_i$ is an idempotent (i.e. a projection). So, $ee_i=e_i$. Hence
$e=e\circ {\bf 1}=e(e_1+e_2+\dots+e_n)=ee_1+ee_2+\dots+ee_n$
and the sum $ee_1+ee_2+\dots+ee_n$ is equal to zero or ${\bf 1}$ since the projections of $\{e_i\}$ are pairwise equivalent by a symmetry.
Since $e$ was arbitrary, the center of $A^{**}$ contains only the projections $0$ and ${\bf 1}$.

The center of $A^{**}$ is an associative $JBW$-algebra. So it is generated by central projections of $A^{**}$.
Hence the center of $A^{**}$ is ${\bf 1}\mathbb{R}$, i.e. $A^{**}$ is a $JBW$-factor.
By Lemma \ref{1.4.3.} $A^{**}$ contains the minimal projections $e_1,e_2,\dots,e_n$.
So $A^{**}$ is a $JBW$-factor of type {\rm I}$_n$.
\end{proof}

\begin{theorem} \label{1.4.6}
Every $AJW$-factor of type {\rm I}$_n$, $n<\infty$, is a $JBW$-factor of type {\rm I}$_n$.
\end{theorem}

\begin{proof}
Let $A$ be an arbitrary $AJW$-factor of type ${\rm I}_n$ ($n<\infty$).
By Proposition~\ref{1.4.5}, $A^{**}$ is a $JBW$-factor of type ${\rm I}_n$.

We show that $A^{**}$ is reflexive. If $n\neq 2$, then $A^{**}$ is
finite-dimensional (see \cite[\S 5.3]{HOS}) and hence reflexive.
If $n=2$, then $A^{**}$ is a spin factor $H\oplus\mathbb{R}\mathbf{1}$,
where $H$ is a real Hilbert space (see \cite[\S 7.5]{HOS}).
The norm $\|\alpha\mathbf{1}+x\|=|\alpha|+\|x\|$ is equivalent to the
Hilbert norm $(\alpha^2+\|x\|^2)^{1/2}$, so $A^{**}$ is reflexive.

The canonical embedding of $A$ into $A^{**}$ is isometric and $A$ is
complete, so $A$ is a closed subspace of $A^{**}$. Since every closed
subspace of a reflexive space is reflexive, $A$ is reflexive; that is,
the canonical embedding $A\to A^{**}$ is surjective. By
Theorem~2.6 the product of $A^{**}$ extends that of $A$, hence this
embedding is an isometric Jordan isomorphism, $A\cong A^{**}$.

Consequently $A\cong (A^{*})^{*}$, so $A$ has a predual. A $JB$-algebra
with a predual is a $JBW$-algebra. Finally, the isomorphism
$A\cong A^{**}$ preserves the center and the projections, so $A$ is a
$JBW$-factor of type ${\rm I}_n$.
\end{proof}

\begin{lemma}\label{lem:csupp}
Let $B$ be a $JB$-algebra, $p,q\in B$ projections and $s_1,\dots,s_k\in B$
symmetries with $U_{s_k}\cdots U_{s_1}p=q$. Then $c(p)=c(q)$ in $B^{**}$.
\end{lemma}

\begin{proof}
It suffices to take $k=1$, $U_sp=q$. Since $U_s^2=U_{s^2}=\mathrm{id}$, $U_s$ is
a Jordan automorphism of $B^{**}$; in particular it preserves order. If $z$ is
a central projection of $B^{**}$, then $L_z$ commutes with $L_s$, hence
$U_sz=2s\circ(s\circ z)-s^2\circ z=2z\circ s^2-z=z$. Therefore
$q=U_sp\le U_sc(p)=c(p)$, so $c(q)\le c(p)$. Since $U_sq=p$, also
$c(p)\le c(q)$.
\end{proof}

\begin{proposition}  \label{1.4.8}
Let $B$ be a $JB$-algebra and $\{q_i\}_{i\in I}$ a family of projections of $B$
such that $U_{q_i}(B)=\mathbb Rq_i$ for all $i$ and the $q_i$ are pairwise
equivalent. Then there is a central projection
$z\in B^{**}$ with $c(q_i)=z$ for all $i$, $zB^{**}$ is a $JBW$-factor of
type {\rm I}, and every $q_i$ is a minimal projection of $zB^{**}$.
\end{proposition}

\begin{proof}
For every $i\in I$, since $U_{q_i}$ is
weak$^*$-continuous on $B^{**}$ and $B$
is weak$^*$-dense in $B^{**}$, we have
\[
U_{q_i}(B^{**})
=\overline{U_{q_i}(B)}^{\,w^*}
=\mathbb Rq_i.
\]
Consequently, every $q_i$ is a minimal
projection of $B^{**}$.

Fix $i_0\in I$ and put $q=q_{i_0}$.
Since the projections $q_i$ are pairwise
equivalent via symmetries, their central
supports in $B^{**}$ coincide. Put
$z=c(q)=c(q_i)$ for all $i\in I$.

Let $w$ be a central projection of the
$JBW$-algebra $zB^{**}$.
Since $w$ is central and $q$ is minimal,
$qw=U_q(w)$ is a projection in $\mathbb Rq$.
Hence either $qw=0$ or $qw=q$.

If $qw=0$, then $q\leq z-w$. By the
definition of the central support of $q$,
we have $z=c(q)\leq z-w$, and hence $w=0$.

If $qw=q$, then $q\leq w$, and therefore
$z=c(q)\leq w\leq z$. Thus $w=z$.

Consequently, $zB^{**}$ has no nontrivial
central projections. By the spectral
properties of its center,
\[
Z(zB^{**})=\mathbb Rz.
\]
Hence $zB^{**}$ is a $JBW$-factor.

Since it contains the minimal projection
$q$, it is a $JBW$-factor of type ${\rm I}$.
Moreover, every $q_i$ belongs to $zB^{**}$
and remains minimal in this algebra.
\end{proof}

\begin{lemma}\label{1.4.10a}
Let $B$ be an $AJW$-factor of type {\rm I}. Then there exists an orthogonal
family $\{q_i\}_{i\in I}$ of minimal projections $q_i$ (i.e. $U_{q_i}(B)=\mathbb Rq_i$),
pairwise equivalent such that $\sup_{i\in I}q_i=1$.
Consequently, $B$ is of type ${\rm I}_n$ with $n=|I|$.
\end{lemma}

\begin{proof}
Since $B$ is of type {\rm I}, it contains a nonzero abelian projection $p$.
In a factor every nonzero abelian projection is minimal, i.e.
$U_p(B)=\mathbb Rp$ (see \cite{Top}). By Zorn's lemma there is a maximal
orthogonal family $\{q_i\}_{i\in I}$ of minimal projections of $B$; it is
nonempty, since $p$ is minimal. Let $q=\sup_i q_i$, which exists because $B$
is an $AJW$-algebra, and suppose that $r=1-q\neq 0$. Since $B$ is a factor,
$c(r)=c(p)=1$, so by the comparison theorem for $AJW$-algebras \cite{Top}
there are nonzero projections $r'\le r$, $p'\le p$ with $r'\sim p'$.
By minimality of $p$ we get $p'=p$. The equivalence is implemented by
symmetries, $r'=U_{s_k}\cdots U_{s_1}(p)$, and $U_{U_s x}=U_sU_xU_s$; hence
$U_{r'}(B)=\mathbb R r'$, i.e. $r'$ is a minimal projection orthogonal to all
$q_i$. This contradicts maximality, so $\sup_i q_i=1$. Applying the same
comparison argument to two minimal projections $q_i,q_j$ (note
$c(q_i)=c(q_j)=1$) shows that $q_i\sim q_j$.
\end{proof}

The following theorem follows by Theorem 3 in \cite{Arzikulov2003}. But
the proof of Theorem 3 in \cite{Arzikulov2003} was not complete.
Therefore, here, we provide a complete proof of the following theorem.

\begin{theorem}\label{1.4.10}
Let $B$ be an $AJW$-factor of type {\rm I}. Then $B$ is a $JBW$-factor of
type {\rm I}.
\end{theorem}

\begin{proof}
\textit{Step 0.} By Lemma~\ref{1.4.10a} there is an orthogonal family
$\{q_i\}_{i\in I}$ of pairwise equivalent minimal projections of $B$ with
$\sup_i q_i=1$, and $B$ is of type ${\rm I}_n$, $n=|I|$. If $n<\infty$, then
$B$ is a $JBW$-factor of type {\rm I} by Theorem~\ref{1.4.6}. So we assume
that $n$ is an infinite cardinal.

\textit{Step 1 (the ambient $JBW$-factor).} By Proposition~\ref{1.4.8} there
is a central projection $z\in B^{**}$ with $c(q_i)=z$ for all $i$ (so
$q_i\le z$) such that $M:=zB^{**}$ is a $JBW$-factor of type {\rm I} in which
every $q_i$ is a minimal projection. Since $M$ contains an infinite orthogonal
family of nonzero projections, $M$ is neither a spin factor (in which every
orthogonal family of nonzero projections has at most two elements) nor
$H_3(\mathbb O)$ (at most three). Hence, by \cite[Section 7.5]{HOS}, there are
$F\in\{\mathbb R,\mathbb C,\mathbb H\}$ and an (infinite-dimensional) Hilbert
space $H$ over $F$ such that $M\cong B(H_F)_{sa}$. A Jordan isomorphism of
$JBW$-algebras is an order isomorphism, hence normal, hence a
weak$^*$-homeomorphism; therefore we may and do identify $M=B(H_F)_{sa}$.
For $\xi,\eta\in H$ let $\xi\eta^*$ denote the operator
$x\mapsto \xi(\eta|x)$, where $(\cdot|\cdot)$ is the $F$-valued inner product,
$F$-linear in the second variable. The minimal projections of $M$ are exactly
the operators $\xi\xi^*$, $\|\xi\|=1$.

\textit{Step 2 (embedding of $B$).} Define $\psi\colon B\to M$ by
$\psi(a)=za$ $(=U_z a)$. Since $z$ is central, $\psi$ is a linear Jordan
homomorphism with $\psi(1)=z$, the unit of $M$. If $\psi(a)=0$, then
$\psi(a^2)=0$, and since $q_i\le z$ we have $U_{q_i}=U_{q_i}U_z$, whence
$U_{q_i}(a^2)=U_{q_i}(za^2)=0$ for all $i$. As $a^2\ge0$ and $\sup_iq_i=1$
in $B$, \cite[Lemma 2.3]{Arzikulov1998} gives $a^2=0$, i.e. $a=0$. Thus
$\psi$ is injective, hence isometric \cite[Proposition 3.4.3]{HOS}, and
$A:=\psi(B)=zB$ is a norm-closed $JB$-subalgebra of $M$ containing $z$,
Jordan isomorphic to $B$. In particular, $A$ is an $AJW$-factor: every
orthogonal family of projections of $A$ has a supremum in $A$. Since $A$ and
$M$ have the same unit, the spectrum of an element of $A$ is the same in $A$
and in $M$; hence $A_+=A\cap M_+$, so the order of $A$ is the restriction of
the order of $M$, and the projections of $A$ are precisely the projections
of $M$ lying in $A$. Note $q_i=zq_i\in A$.

Moreover, $A$ is weak$^*$-dense in $M$: $B$ is weak$^*$-dense in $B^{**}$ and
$U_z$ is weak$^*$-continuous.

\textit{Step 3 ($A$ contains all minimal projections of $M$).} Let
$q=\xi\xi^*\in A$, $\|\xi\|=1$. For $\eta\in H_{\mathbb F}$ put
\[
R_\xi(\eta)=\xi\eta^*+\eta\xi^*.
\]
For every $a\in A$, since $a=a^*$, we have
\[
R_\xi(a\xi)=qa+aq=2q\circ a\in A.
\]
Moreover, $R_\xi$ is a bounded real-linear operator with
$\|R_\xi(\eta)\|\le2\|\eta\|$.

The map $a\mapsto a\xi$ is weak-$*$-to-weak continuous on $M$ (the functionals
$a\mapsto\mathrm{Re}(\zeta|a\xi)$ are linear combinations of vector states),
and its image $\{a\xi:a\in M\}$ contains $\xi^\perp$, since
$R_\xi(\eta)\xi=\eta$ for $\eta\perp\xi$. As $A$ is weak-$*$ dense in $M$, the
weak closure of the real subspace $D=\{a\xi:a\in A\}$ contains
$\{a\xi:a\in M\}\supseteq\xi^\perp$. Since $D$ is convex, its weak and norm
closures coincide (Mazur's theorem); hence
$\xi^\perp\subseteq\overline{D}^{\,\|\cdot\|}$. Since $R_\xi$ is bounded and
$A$ is norm closed, $R_\xi(\eta)\in A$ for every $\eta\perp\xi$.
If moreover
$\|\eta\|=1$, then $R_\xi(\eta)^2=\xi\xi^*+\eta\eta^*$, so
\[
\eta\eta^*=R_\xi(\eta)^2-q\in A.
\tag{$*$}
\]
Now let $\zeta\in H_{\mathbb F}$, $\|\zeta\|=1$, be arbitrary, and let
$q_1=\xi\xi^*$. Since $\dim H_{\mathbb F}=\infty$, there is a unit vector
$\eta$ orthogonal to both $\xi$ and $\zeta$. By $(*)$, $\eta\eta^*\in A$;
applying $(*)$ to $\eta\eta^*$ (i.e. with $R_\eta$ in place of $R_\xi$), we
get $\zeta\zeta^*\in A$. Thus every minimal projection of $M$ lies in $A$.

\textit{Step 4 ($A$ contains all projections of $M$).} Let $e\in M$ be a
projection, $\{\zeta_k\}$ an orthonormal basis of $eH$, and
$e_k=\zeta_k\zeta_k^*$; then $e=\sup_k e_k$ in $M$ and $e_k\in A$ by Step 3.
Let $f=\sup_k e_k$ in $A$. Since $e_k\le f$ for all $k$, we have $e\le f$ in
$M$. Suppose $g=f-e\neq 0$. Choose a unit vector $\zeta\in gH$ and put
$p=\zeta\zeta^*\in A$. Then $p\le g\le f$ and $p\perp e$, so $p\perp e_k$
for all $k$. Hence $f-p$ is a projection of $A$ with $e_k\le f-p$ for all $k$
and $f-p<f$, which contradicts $f=\sup_A e_k$. Therefore $e=f\in A$.

\textit{Step 5 (conclusion).} By the spectral theorem,
\[
M=\overline{\operatorname{span}_{\mathbb R}P(M)}^{\|\cdot\|}.
\]
Since $A$ is norm-closed and $P(M)\subseteq A$, we obtain $A=M$.
Consequently, $\psi$ is an isometric Jordan isomorphism of $B$ onto the
$JBW$-factor $M$ of type ${\rm I}$. Since $\psi$ is also an order isomorphism,
$B$ is monotone complete and $\{\omega\circ\psi\}$, $\omega$ a normal state of
$M$, is a separating family of normal states on $B$. Hence $B$ is a
$JBW$-factor of type ${\rm I}$.
\end{proof}

\begin{remark}\label{rem:type-unique}
In the proof, $B\cong B(H_F)_{sa}$, and $\psi$ preserves suprema. Hence for
every orthogonal family of minimal projections of $B$ with supremum $1$ its
cardinality equals $\dim_F H$. Thus, for infinite $n$, the type ${\rm I}_n$
of an $AJW$-factor is uniquely determined.
\end{remark}

\begin{remark} \label{1.4.4}
Let $A$ be an $AJW$-factor of type {\rm I}, and let $q$ be a minimal projection of $A$.
Then $A$ is a $JBW$-factor of type {\rm I} by Theorem \ref{1.4.10}.
If $\phi(\lambda q)=\lambda$, then the map $\phi:U_q(A)\to{\bf R}$ is an isometric isomorphism. By the continuity, linearity and normality of the operator $U_q$ on $A$, the map $\phi\circ U_q:A\to{\bf R}$ is a normal state on $A$.
\end{remark}

\begin{corollary}\label{1.4.12}
The space $N$ of all normal linear functionals
on an arbitrary $AJW$-factor $A$ of type ${\rm I}$
coincides with the norm closure in $A^*$ of the
linear span of all states $\phi\circ U_q$, where
$q$ is a minimal projection of $A$ and
$\phi\circ U_q$ is defined as in
Remark~\ref{1.4.4}.
\end{corollary}

\begin{proof}
By Theorem~\ref{1.4.10}, $A$ is a $JBW$-factor
of type ${\rm I}$. Hence, by
Theorem~\ref{0.2.6},
$N$ is the predual of $A$. In particular, $N$ is
a norm-closed subspace of $A^*$ and $N^*$ is
canonically isometrically isomorphic to $A$.

Let $K$ be the set of all states
$\phi_q=\phi\circ U_q$, where $q$ runs through
the minimal projections of $A$, and let $V$
be the norm closure of
$\operatorname{span}_{\mathbb R}K$ in $A^*$.
By Remark~\ref{1.4.4}, every $\phi_q$ is normal.
Hence $V\subseteq N$.

\textit{Step 1: every nonzero projection in $A$
dominates a minimal projection.}
Let $e\in P(A)$, $e\neq0$, and let $p$ be a
minimal projection of $A$ (it exists since $A$
is of type ${\rm I}$). Since $A$ is a factor,
$c(e)=c(p)=1$. Hence, by the comparison theorem
for $AJW$-algebras (see the proof of
Lemma~\ref{1.4.10a}), there are nonzero
projections $e'\leq e$ and $p'\leq p$ with
$e'\sim p'$. By minimality of $p$ we get $p'=p$.
The equivalence is implemented by symmetries,
$e'=U_{s_k}\cdots U_{s_1}(p)$, and
$U_{U_sx}=U_sU_xU_s$; hence
$U_{e'}(A)=\mathbb Re'$, i.e. $e'$ is a minimal
projection of $A$ with $e'\leq e$.

\textit{Step 2: $K$ separates the points of $A$.}
Let $a\in A$, $a\neq0$. Replacing $a$ by $-a$,
if necessary, we may assume that the positive
part $a^+$ of $a$ is nonzero.

Put $\varepsilon=\|a^+\|/2>0$, and let
\[
e=\chi_{(\varepsilon,\infty)}(a)
\]
be the spectral projection of $a$ corresponding
to the interval $(\varepsilon,\infty)$, taken
in the weak$^*$-closed associative
$JBW$-subalgebra of $A$ generated by $a$ and $1$.
Since $\|a^+\|=\max\operatorname{sp}(a)>\varepsilon$,
we have $e\neq0$. Moreover, $e$ operator commutes
with $a$, and
\[
U_e(a)=a\circ e\geq\varepsilon e.
\]

By Step~1, there exists a minimal projection
$q\leq e$. Since $q\leq e$, we have
$U_qU_e=U_q$ and $U_q(e)=q$. Using the
positivity of $U_q$, we obtain
\[
U_q(a)=U_q(U_e(a))\geq\varepsilon\,U_q(e)=\varepsilon q.
\]
Since $U_q(A)=\mathbb Rq$, we have
$U_q(a)=\lambda q$ for some $\lambda\in\mathbb R$,
and $\lambda q\geq\varepsilon q$ with $q\neq0$
gives $\lambda\geq\varepsilon$. Therefore, since
$\phi(q)=1$,
\[
\phi_q(a)=\phi(U_q(a))=\lambda\phi(q)
=\lambda\geq\varepsilon>0.
\]
Thus, for every nonzero element of $A$, there
exists a state in $K$ which does not vanish on
that element; that is, $K$ separates the points
of $A$.

\textit{Step 3: $V=N$.}
Suppose that $V\neq N$. Since $V$ is a proper
closed linear subspace of $N$, by the
Hahn--Banach theorem there exists a nonzero
$\delta\in N^*$ such that $\delta|_V=0$.
Since $N^*$ is canonically isometrically
isomorphic to $A$, there exists a nonzero
element $b\in A$ such that
\[
\delta(\omega)=\omega(b),
\qquad \omega\in N.
\]
In particular, since $K\subseteq V$, we have
\[
\phi_q(b)=\delta(\phi_q)=0
\]
for every minimal projection $q$ of $A$. By
Step~2, this implies $b=0$, which contradicts
the choice of $b$. Therefore, $V=N$.
\end{proof}

\section{Extensions of Probability Measures to States on AJW-factors of type {\rm I}}\label{sec:measures}

\medskip

\noindent
\begin{definition} \label{1.12.1}
Let $A$ be an $AJW$-algebra and let $P(A)$ be its lattice of projections.

(a) A {\it measure} on $P(A)$ is a nonnegative real-valued function $\mu$ on $P(A)$ such that $\mu(0)=0$ and $\mu(p+q)=\mu(p)+\mu(q)$ whenever $p$ and $q$ are orthogonal projections.

(b) A measure $\mu$ on $P(A)$ will be called a {\it measure on} $A$, and a {\it probability measure on} $A$ if $\mu(1)=1$.
\end{definition}

If $\rho$ is a state on the $AJW$-algebra $A$, then its restriction $\rho\vert_{P(A)}=\mu$ is clearly a probability measure. Conversely, suppose that a probability measure $\mu$ is given on $P(A)$. In the most general setting, the problem of the existence of a state $\rho$ on $A$ whose restriction is $\mu$ has a negative answer: there are probability measures on a spin factor that do not extend to states (see Example \ref{1.12.2}). For $AJW$-factors of type {\rm I}$_n$,
$n\neq 2$, the problem has a positive answer (Theorem~\ref{1.12.4}).

\medskip

\noindent

Since, by Theorem \ref{1.4.10}, every $AJW$-factor of type {\rm I}$_n$
is a $JBW$-factor of type {\rm I}$_n$ (for every cardinal $n$), the following theorem holds by \cite{BunceWright1985}, \cite{BunceWright1989}.

\noindent
\begin{theorem} \label{1.12.4}
Let $A$ be an $AJW$-factor of type {\rm I}$_n$, where $n$ is a cardinal number, $n\neq 2$.
Then every probability measure on $A$ admits a unique extension to a state on $A$.
\end{theorem}

Throughout this subsection $X$ is an extremally disconnected compact
Hausdorff space, $\mathbb F\in\{\mathbb R,\mathbb C,\mathbb H\}$, and $H$ is a
Hilbert space over $\mathbb F$ with $\dim_{\mathbb F}H\ge3$. Put
\[
M=B(H)_{sa},\qquad B=C(X,M).
\]
We identify $M$ with the subalgebra of constant functions. The Jordan product
is $a\circ b=(ab+ba)/2$, and $B$ carries the supremum norm. The centre of $B$
is $Z(B)=C(X,\mathbb R{\bf 1})$: if $a\in Z(B)$, then, applying
$L_aL_b=L_bL_a$ to constant functions $b,c\in M$ and evaluating at $x\in X$,
we see that $a(x)\in Z(M)=\mathbb R{\bf 1}$ for every $x$; the converse
inclusion is clear. Hence the central projections of $B$ are exactly the
functions $\chi_Y{\bf 1}$, where $Y\subseteq X$ is clopen. Since $X$ is
extremally disconnected, it is totally disconnected and has a base of clopen
sets.

Let $\mathfrak R$ denote the set of all elements of the form
\[
s=\sum_{i=1}^{m}z_ia_i,
\]
where $z_1,\dots,z_m$ are pairwise orthogonal central projections with
$z_1+\cdots+z_m={\bf 1}$ and $a_1,\dots,a_m\in M$ (step functions with
clopen steps). Clearly $\mathfrak R\subseteq B$, and, by passing to common
refinements $\{z_iw_j\}$ of central decompositions, $\mathfrak R$ is a real
linear subspace of $B$ containing ${\bf 1}$.

\begin{theorem}\label{1.12.5}
Let $X$ be an extremally disconnected compact Hausdorff space,
$\mathbb F\in\{\mathbb R,\mathbb C,\mathbb H\}$, and let $H$ be a Hilbert
space over $\mathbb F$ with $\dim_{\mathbb F}H\ge3$. Let $P(C(X,B(H)_{sa}))$
be the set of all projections of the Jordan algebra $C(X,B(H)_{sa})$, and let
$\mu\colon P(C(X,B(H)_{sa}))\to[0,\infty)$ be a finitely additive probability
measure. Then there exists a unique state $\rho$ on $C(X,B(H)_{sa})$ such
that
\[
\rho|_{P(C(X,B(H)_{sa}))}=\mu .
\]
\end{theorem}

\medskip
\noindent\textbf{Local functionals.}
Let $z\in P(Z(B))$. If $\mu(z)>0$, define a probability measure $\mu_z$ on
$P(M)$ by
\[
\mu_z(p)=\frac{\mu(zp)}{\mu(z)},\qquad p\in P(M).
\]
Indeed, $\mu_z(0)=0$, $\mu_z({\bf 1})=1$, and for orthogonal $p,q\in P(M)$
the projections $zp$, $zq$ are orthogonal, so that
$\mu_z(p+q)=\mu_z(p)+\mu_z(q)$. By Theorem~\ref{1.12.4} there is a unique
state $\rho_z$ on $M$ with $\rho_z|_{P(M)}=\mu_z$. Define $\phi_z$ on $zM$ by
\[
\phi_z(za)=\mu(z)\rho_z(a),\qquad a\in M .
\]
This is well defined, because $a\mapsto za$ is injective on $M$ for $z\neq0$.
If $\mu(z)=0$ (in particular if $z=0$), put $\phi_z=0$.

\begin{lemma}\label{l:local}
For every $z\in P(Z(B))$ the functional $\phi_z$ is a positive linear
functional on $zM$ such that
\begin{equation}\label{eq:local}
\phi_z(zp)=\mu(zp),\qquad p\in P(M).
\end{equation}
Moreover, if $z_1,\dots,z_m\in P(Z(B))$ are pairwise orthogonal and
$z=z_1+\cdots+z_m$, then
\begin{equation}\label{eq:compat}
\phi_z(za)=\sum_{i=1}^m\phi_{z_i}(z_ia),\qquad a\in M .
\end{equation}
\end{lemma}

\begin{proof}
If $\mu(z)>0$, positivity and \eqref{eq:local} follow from the definition. If
$\mu(z)=0$, then for $p\in P(M)$ we have $zp\le z$, hence
$0\le\mu(zp)\le\mu(z)=0$, and \eqref{eq:local} holds with $\phi_z=0$.

For \eqref{eq:compat}, consider the linear functionals on $M$
\[
\alpha(a)=\phi_z(za),\qquad \beta(a)=\sum_{i=1}^m\phi_{z_i}(z_ia).
\]
Both are positive, hence bounded. For $p\in P(M)$ the projections
$z_1p,\dots,z_mp$ are pairwise orthogonal with sum $zp$, so by
\eqref{eq:local} and finite additivity
\[
\beta(p)=\sum_{i=1}^m\mu(z_ip)=\mu(zp)=\alpha(p).
\]
By the spectral theorem, the real linear span of $P(M)$ is norm dense in $M$.
Hence $\alpha=\beta$.
\end{proof}

\begin{lemma}\label{1.12.51}
For $s=\sum_{i=1}^m z_ia_i\in\mathfrak R$ put
\[
\phi(s)=\sum_{i=1}^m\phi_{z_i}(z_ia_i).
\]
Then:
\begin{enumerate}
\item[(i)] $\phi$ is well defined, i.e.\ independent of the representation
of $s$;
\item[(ii)] $\phi$ is linear on $\mathfrak R$;
\item[(iii)] $\phi(s)\ge0$ for every $s\in\mathfrak R\cap B_+$, and
$\phi({\bf 1})=1$;
\item[(iv)] $|\phi(s)|\le\|s\|$ for every $s\in\mathfrak R$;
\item[(v)] $\phi(q)=\mu(q)$ for every $q\in P(\mathfrak R)=P(B)\cap\mathfrak R$.
\end{enumerate}
\end{lemma}

\begin{proof}
(i) Suppose $\sum_i z_ia_i=\sum_j w_jb_j$ with two central decompositions of
${\bf 1}$. Multiplying by the central projection $z_iw_j$ gives
$z_iw_ja_i=z_iw_jb_j$. If $z_iw_j\neq0$, then $z_iw_j=\chi_Y{\bf 1}$ with
$Y\neq\emptyset$, and since $a_i,b_j$ are constant functions, $a_i=b_j$. Using
\eqref{eq:compat} twice,
\[
\sum_i\phi_{z_i}(z_ia_i)=\sum_{i,j}\phi_{z_iw_j}(z_iw_ja_i)
=\sum_{i,j}\phi_{z_iw_j}(z_iw_jb_j)=\sum_j\phi_{w_j}(w_jb_j).
\]

(ii) Homogeneity is clear. Let $s=\sum_{i=1}^{m_1}x_ia_i$ and
$t=\sum_{j=1}^{m_2}y_jb_j$. Then
$s+t=\sum_{i,j}x_iy_j(a_i+b_j)$, and by (i), the linearity of each
$\phi_{x_iy_j}$ and \eqref{eq:compat},
\[
\phi(s+t)=\sum_{i,j}\phi_{x_iy_j}(x_iy_ja_i)+\sum_{i,j}\phi_{x_iy_j}(x_iy_jb_j)
=\phi(s)+\phi(t).
\]

(iii) Let $s=\sum_iz_ia_i\ge0$. Since the $z_i$ are pairwise orthogonal,
$a_i\ge0$ whenever $z_i\neq0$. Hence $\phi_{z_i}(z_ia_i)\ge0$ for all $i$, and
$\phi(s)\ge0$. Moreover, $\phi({\bf 1})=\phi_{{\bf 1}}({\bf 1})=\mu({\bf 1})=1$.

(iv) If $s\in\mathfrak R$, then $-\|s\|{\bf 1}\le s\le\|s\|{\bf 1}$, and by
(ii), (iii) we get $|\phi(s)|\le\|s\|\phi({\bf 1})=\|s\|$.

(v) If $q=\sum_iz_ia_i$ is a projection, then $a_i\in P(M)$ whenever
$z_i\neq0$, and the projections $z_ia_i$ are pairwise orthogonal with sum $q$.
By \eqref{eq:local} and finite additivity,
$\phi(q)=\sum_i\mu(z_ia_i)=\mu(q)$.
\end{proof}

\begin{lemma}\label{l:dense}
\begin{enumerate}
\item[(i)] For every $a\in B$ and $\varepsilon>0$ there exist a finite
partition of $X$ into nonempty clopen sets $Q_1,\dots,Q_l$ and points
$x_1,\dots,x_l\in X$ such that
\[
\Big\|a-\sum_{k=1}^l\chi_{Q_k}a(x_k)\Big\|\le\varepsilon .
\]
In particular, $\mathfrak R$ is norm dense in $B$. If $a\ge0$, the
approximants are positive; if $a\in P(B)$, they belong to $P(\mathfrak R)$.
\item[(ii)] The real linear span of $P(\mathfrak R)$ is norm dense in $B$.
\end{enumerate}
\end{lemma}

\begin{proof}
(i) For each $x\in X$ choose, by continuity of $a$ and the clopen base of
$X$, a clopen neighbourhood $U_x$ of $x$ with $\|a(y)-a(x)\|\le\varepsilon$
for $y\in U_x$. By compactness, $X=U_{x_1}\cup\dots\cup U_{x_l}$. Put
$Q'_k=U_{x_k}\setminus\bigcup_{j<k}U_{x_j}$; these are pairwise disjoint
clopen sets covering $X$, and $\|a(y)-a(x_k)\|\le\varepsilon$ for
$y\in Q'_k\subseteq U_{x_k}$. Discarding the empty sets $Q'_k$ and
renumbering, we obtain the first assertion. The statements on positive
elements and projections follow because the values $a(x_k)$ are positive,
respectively projections.

(ii) Each value $a(x_k)$ of a step function is a norm limit of finite real
linear combinations of projections of $M$ (spectral theorem). Combined with
(i), this proves (ii).
\end{proof}

\medskip
\noindent\textbf{Norm continuity of $\mu$ on $P(B)$.}
The argument below adapts the isoclinic-projection method of
\cite[Proposition~3.5]{EPV}, without assuming that the algebra is a $JBW$-algebra; the
finite-dimensional Gleason theorem for $H_3(\mathbb R)$ is used explicitly.

In Lemmas~\ref{l:mass}--\ref{l:pair}, $z=\chi_Y{\bf 1}$ for a nonempty clopen
set $Y\subseteq X$, and $\nu$ denotes an arbitrary finitely additive positive
measure on $P(zB)$ (not necessarily normalised). Operator-valued functions
defined on $Y$ are extended by zero outside $Y$ whenever they represent
elements of $zB$. All operator-valued functions are norm continuous; adjoints,
inverses of invertible operators and positive square roots are taken in the
real, complex or quaternionic operator algebras, and all formulas use only
real scalar coefficients, so that continuity is preserved by the continuous
functional calculus.

\begin{lemma}\label{l:mass}
Let $D\subseteq zB$ be a Jordan subalgebra isomorphic to $H_3(\mathbb R)$, with
unit $e$. Then for all $f,g\in P(D)$,
\[
|\nu(f)-\nu(g)|\le\nu(e)\|f-g\|\le\nu(z)\|f-g\| .
\]
\end{lemma}

\begin{proof}
Since $e\le z$, finite additivity and positivity give $\nu(e)\le\nu(z)$, and
$\nu(f)\le\nu(e)$ for every $f\in P(D)$. If $\nu(e)=0$, then $\nu$ vanishes on
$P(D)$. Otherwise $\nu/\nu(e)$ is a finitely additive probability measure on
$P(D)\cong P(H_3(\mathbb R))$; finite additivity suffices, because every
orthogonal family of nonzero projections in $H_3(\mathbb R)$ has at most three
members. By Gleason's theorem for $\mathbb R^3$ \cite{Gleason}, it extends to
a state $\rho$ on $D$. A Jordan isomorphism between $JB$-algebras is
isometric, and $\|\rho\|=\rho(e)=1$. Thus
\[
|\nu(f)-\nu(g)|=\nu(e)|\rho(f-g)|\le\nu(e)\|f-g\| .
\]
\end{proof}

\begin{lemma}\label{l:iso}
Let $K$ be a nonzero Hilbert space over $\mathbb F$, and let
$V,W\colon Y\to B(K,H)$ be norm-continuous functions whose values are
isometries. Set $f=VV^*$, $g=WW^*$ and $d=\|f-g\|$, and assume $0<d<1$.
Suppose that there is a norm-continuous isometry-valued function
$E\colon Y\to B(K,H)$ with $V^*E=W^*E=0$. Then, after replacing $W$ by a
norm-continuous isometry-valued function with the same range, there exists a
norm-continuous isometry-valued function $Z\colon Y\to B(K,H)$ with
\[
V^*Z=W^*Z=cI_K,\qquad c=\sqrt{1-d^2},
\]
and whose range is contained in the sum of the ranges of $V$, $W$ and $E$. In
particular, $h=ZZ^*$ satisfies $\|f-h\|=\|g-h\|=d$.
\end{lemma}

\begin{proof}
At each point of $Y$ put $S=V^*W$. For a unit vector $k\in K$ and $\xi=Vk$ we
have $(1-g)\xi=(1-g)f\xi=(f-g)f\xi$, hence $\|(1-g)\xi\|\le d$ and
$\langle SS^*k,k\rangle=\langle g\xi,\xi\rangle\ge1-d^2$. Thus
$SS^*\ge(1-d^2)I$, and similarly $S^*S\ge(1-d^2)I$. Hence $S$ is invertible
and its polar unitary $U=S(S^*S)^{-1/2}$ is norm continuous. Replacing $W$ by
$WU^*$ (which does not change $g$), we obtain
$C:=V^*W=(SS^*)^{1/2}\ge cI$. Put
\[
D=\Big(\frac{I+C}{2}\Big)^{1/2},\qquad
L=(V+W)\big(2(I+C)\big)^{-1/2},\qquad R=cD^{-1}.
\]
Since $(V+W)^*(V+W)=2(I+C)$, we have $L^*L=I$ and $V^*L=W^*L=D$. As
$D^2\ge\frac{1+c}{2}I\ge c^2I$, we get $0\le R\le I$. Also $L^*E=0$.
Consequently
\[
Z=LR+E(I-R^2)^{1/2}
\]
is an isometry with $V^*Z=W^*Z=DR=cI$, and its range lies in the sum of the
ranges of $V$, $W$ and $E$.

Finally, $V_2=(Z-cV)/d$ is an isometry with $V^*V_2=0$. In the orthogonal sum
of the ranges of $V$ and $V_2$, the operator $f-h$ has the block matrix
\[
\begin{pmatrix}d^2&-cd\\-cd&-d^2\end{pmatrix}\otimes I_K,
\]
whose square is $d^2I$, and $f-h$ vanishes on the orthogonal complement. Hence
$\|f-h\|=d$. The equality $\|g-h\|=d$ follows in the same way, using $W$ and
$W^*Z=cI$.
\end{proof}

\begin{lemma}\label{l:embed}
Let $V,Z\colon Y\to B(K,H)$ be norm-continuous isometry-valued functions with
$V^*Z=cI$, $0<c<1$. If there is a norm-continuous isometry-valued function
$F\colon Y\to B(K,H)$ whose range is orthogonal to the ranges of $V$ and $Z$,
then $VV^*$ and $ZZ^*$ belong to a Jordan subalgebra of $zB$ isomorphic to
$H_3(\mathbb R)$. If $\dim K=1$ (and $\dim H\ge3$), the same conclusion holds
on each piece of a suitable finite partition of $Y$ into clopen sets, without
assuming the existence of $F$.
\end{lemma}

\begin{proof}
Put $V_1=V$, $V_2=(Z-cV)/\sqrt{1-c^2}$ and $V_3=F$. These are mutually
orthogonal isometries, i.e.\ $V_i^*V_j=\delta_{ij}I$. Hence the map
\[
(a_{ij})\longmapsto\sum_{i,j=1}^3a_{ij}V_iV_j^*,\qquad (a_{ij})\in H_3(\mathbb R),
\]
is multiplicative on $M_3(\mathbb R)$, maps symmetric matrices to
self-adjoint elements of $zB$, and is injective; so it is an injective Jordan
homomorphism. Its range contains $VV^*$ and $ZZ^*$, since
$Z=cV_1+\sqrt{1-c^2}\,V_2$.

If $\dim K=1$, identify $K$ with $\mathbb F$. For $y\in Y$ let $P(y)$ be the
projection onto the sum of the ranges of $V_1(y)$ and $V_2(y)$; $P$ is norm
continuous. Since $\dim H\ge3$, choose a unit vector $\xi$ with
$P(y_0)\xi=0$. Then $(1-P(y))\xi\neq0$ for $y$ in a neighbourhood of $y_0$,
and $F(y)\colon\lambda\mapsto(1-P(y))\xi\lambda/\|(1-P(y))\xi\|$ is a
norm-continuous isometry-valued function there. By compactness and the clopen
base, we obtain a finite partition of $Y$ into clopen sets on each of which
such an $F$ exists, and the first part applies on each piece.
\end{proof}

\begin{lemma}\label{l:pair}
Under the assumptions of Lemma~\ref{l:iso}, suppose that either $\dim K=1$,
or there exists a further norm-continuous isometry-valued function
$F\colon Y\to B(K,H)$ whose range is orthogonal to the ranges of $V$, $W$ and
$E$. Then
\[
|\nu(f)-\nu(g)|\le2\nu(z)\|f-g\| .
\]
The same estimate holds trivially if $\|f-g\|=0$.
\end{lemma}

\begin{proof}
Construct $Z$ and $h=ZZ^*$ as in Lemma~\ref{l:iso}. In the second case, $F$ is
orthogonal to the range of $Z$ as well, since this range lies in the sum of
the ranges of $V$, $W$ and $E$. Thus Lemma~\ref{l:embed} applies to both pairs
$(V,Z)$ and $(W,Z)$; in the case $\dim K=1$ we use a common refinement of the
two finite clopen partitions. On each piece $Y_k$ (with $z_k=\chi_{Y_k}{\bf 1}$)
Lemma~\ref{l:mass} gives
\[
|\nu(z_kf)-\nu(z_kh)|\le\nu(z_k)d,\qquad |\nu(z_kg)-\nu(z_kh)|\le\nu(z_k)d .
\]
Adding these estimates over $k$ and using finite additivity and
$\sum_k\nu(z_k)=\nu(z)$, we get
$|\nu(f)-\nu(g)|\le2\nu(z)d$.
\end{proof}

\begin{proposition}\label{p:continuity}
The measure $\mu$ is uniformly norm continuous on $P(B)$. More precisely,
if $p,q\in P(B)$ and $\delta=\|p-q\|<1/16$, then
\[
|\mu(p)-\mu(q)|\le
\begin{cases}32n\delta, & n=\dim_{\mathbb F}H<\infty,\\[2pt]
8\delta, & \dim_{\mathbb F}H=\infty .\end{cases}
\]
\end{proposition}

\begin{proof}
\emph{Step 1: two elementary constructions.} (a) For projections $a,b$ with
$\eta=\|a-b\|<1$ put
\[
w=ba+(1-b)(1-a),\qquad u=w(w^*w)^{-1/2}.
\]
Then $w^*w=1-(a-b)^2\ge(1-\eta^2)1$, and the same bound holds for $ww^*$, so
$w$ is invertible and $u$ is unitary. Since $wa=ba=bw$ and $w^*w$ commutes with
$a$, we get $uau^*=b$. Moreover, $w-1=(b-a)(2a-1)$, so $\|w-1\|\le\eta$, and
$\|u-w\|=\|1-(w^*w)^{1/2}\|\le1-\sqrt{1-\eta^2}\le\eta$. Hence
$\|u-1\|\le2\eta$. These formulas preserve norm continuity.

(b) Let $H=K\oplus K^\perp$. For a norm-continuous function
$S\colon Y\to B(K,K^\perp)$ denote by $P_S$ the projection onto the graph of
$S$; its range is parametrised by the isometry
$(I,S)(I+S^*S)^{-1/2}$. For any such $S,T$,
\[
\|P_S-P_T\|\le\|S-T\| .
\]
Indeed, a vector $(k,Sk)$ has distance at most
$\|(S-T)k\|\le\|S-T\|\,\|(k,Sk)\|$ from the graph of $T$, so
$\|(1-P_T)P_S\|\le\|S-T\|$, and symmetrically
$\|(1-P_S)P_T\|\le\|S-T\|$; for projections, $\|P_S-P_T\|$ is the maximum of
these two norms.

\emph{Step 2: change of coordinates.} By Step~1(a), norm continuity of $p$ and
the clopen base, there are a finite partition of $X$ into clopen sets and, on
each piece $Y$, a norm-continuous unitary-valued function $v$ and a constant
projection $p_0$ with $p=vp_0v^*$ on $Y$. Put $z=\chi_Y{\bf 1}$. The map
$r\mapsto vrv^*$ is a Jordan automorphism of $zB$ preserving projections,
orthogonality and norms, so
\[
\nu(r)=\mu(vrv^*),\qquad r\in P(zB),
\]
is a finitely additive positive measure on $P(zB)$ with $\nu(z)=\mu(z)$ (we do
not assume unitary invariance of $\mu$). Replacing $p,q$ by $p_0$ and
$q'=v^*zqv$, we have $\|p_0-q'\|\le\delta$ and
$|\mu(zp)-\mu(zq)|=|\nu(p_0)-\nu(q')|$. Since $\sum_Y\mu(z)=\mu({\bf 1})=1$,
it suffices to prove on each piece the corresponding estimate with $\mu(z)$ as
a factor.

So let $K=p_0H$, and assume $K\neq0$ (if $K=0$, then $q'=0$, because
$\|q'\|\le\delta<1$). Since $\|p_0-q'\|\le\delta<1$, the range of $q'$ is
the graph of
\[
T=(1-p_0)q'p_0\big(p_0q'p_0|_K\big)^{-1}\colon K\to K^\perp .
\]
Indeed, for $k\in K$ we have $\|(1-q')k\|=\|(p_0-q')k\|\le\delta\|k\|$, so the
compression $p_0q'p_0|_K$ is invertible; and for $\xi\in q'H$,
$\|(1-p_0)\xi\|=\|(q'-p_0)\xi\|\le\delta\|\xi\|$ and
$\|p_0\xi\|\ge\sqrt{1-\delta^2}\,\|\xi\|$, so $p_0$ maps $q'H$ bijectively
onto $K$. Hence $\|T\|\le\delta/\sqrt{1-\delta^2}\le2\delta$.

\emph{Step 3: the rank-one case.} Assume $\dim K=1$ and
$\delta<1/4$. Since $\dim H\ge3$, choose a decomposition
$K^\perp=K_1\oplus K_2$ with $K_1,K_2\neq0$. Write $T=T_1+T_2$ with
$T_i\colon K\to K_i$, and put $r=P_{T_1}$. By Step~1(b),
\[
\|p_0-r\|\le\|T_1\|\le2\delta,\qquad \|r-q'\|\le\|T_2\|\le2\delta,
\]
and both distances are less than $1$.

For the pair $(p_0,r)$, take $V$ the inclusion of $K$, $W$ the graph isometry
of $T_1$ (with range in $K\oplus K_1$), and $E$ a fixed isometry from $K$ into
$K_2$; then $V^*E=W^*E=0$. For the pair $(r,q')$, take $V$ the graph isometry
of $T_1$, $W$ the graph isometry of $T$, and $E=J\iota$, where
$\iota\colon K\to K_1$ is a fixed isometry and
\[
J=(-T_1^*,I_{K_1})(I_{K_1}+T_1T_1^*)^{-1/2}\colon K_1\longrightarrow K\oplus K_1 .
\]
$J$ is an isometry onto the orthogonal complement of the graph of $T_1$ in
$K\oplus K_1$, and its range is also orthogonal to the graph of $T$, because
the remaining component of that graph lies in $K_2$. Applying
Lemma~\ref{l:pair} (case $\dim K=1$) to both pairs, we obtain
\begin{equation}\label{eq:rank-one}
|\nu(p_0)-\nu(q')|\le2\nu(z)\big(\|p_0-r\|+\|r-q'\|\big)\le8\mu(z)\delta .
\end{equation}
Summing over the pieces of the partition, we get
$|\mu(p)-\mu(q)|\le8\delta$ for rank-one $p,q\in P(B)$ with $\|p-q\|<1/4$;
the same argument applies on any clopen piece and to measures of arbitrary
mass.

\emph{Step 4: the case $n=\dim_{\mathbb F}H<\infty$.} On a piece as in Step~2,
let $k=\dim K\le n$, choose an orthonormal basis of $K$, and let
$p_1,\dots,p_k$ be the images under $v(\cdot)v^*$ of the corresponding
rank-one projections. These are pairwise orthogonal norm-continuous rank-one
projections with sum $zp$. Let $u$ be the unitary of Step~1(a) with $a=zp$,
$b=zq$, and put $q_i=up_iu^*$. Then the $q_i$ are pairwise orthogonal with sum
$zq$, and
\[
\|p_i-q_i\|\le2\|u-1\|\le4\delta<1/4 .
\]
By Step~3 (applied on this piece),
\[
|\mu(zp)-\mu(zq)|\le\sum_{i=1}^k|\mu(p_i)-\mu(q_i)|\le k\cdot8\mu(z)\cdot4\delta
\le32n\mu(z)\delta .
\]
Summing over the pieces gives the estimate $32n\delta$.

\emph{Step 5: the case $\dim_{\mathbb F}H=\infty$.} On a piece as in Step~2
we may replace $p_0$ and $q'$ by $z-p_0$ and $z-q'$; this preserves their
distance and $|\nu(p_0)-\nu(q')|$. Hence we may assume
$\dim K\le\dim K^\perp$, so that $\dim K^\perp=\dim H$ is infinite. Split
$K^\perp=K_1\oplus K_2$ with $\dim K_1=\dim K_2=\dim K^\perp$. By infinite
cardinal arithmetic (also for nonseparable spaces), each $K_i$ contains two
mutually orthogonal isometric copies of $K$. Define $T_1$, $T_2$ and $r$ as in
Step~3. For the pair $(p_0,r)$ take two fixed mutually orthogonal isometries
$E,F\colon K\to K_2$. For the pair $(r,q')$ take $E=J\iota_1$, $F=J\iota_2$,
where $\iota_1,\iota_2\colon K\to K_1$ are fixed isometries with orthogonal
ranges and $J$ is as in Step~3. In both cases $V$, $W$ are the graph
isometries, and the hypotheses of Lemma~\ref{l:pair} (second case) are
satisfied. Therefore
\[
|\nu(p_0)-\nu(q')|\le2\nu(z)\big(\|p_0-r\|+\|r-q'\|\big)\le8\mu(z)\delta .
\]
Summing over the pieces and using $\sum_Y\mu(z)=1$ completes the proof.
\end{proof}

\begin{proof}[Proof of Theorem~\ref{1.12.5}]
\emph{Existence.} By Lemma~\ref{1.12.51}, $\phi$ is a linear functional on
$\mathfrak R$ with $|\phi(s)|\le\|s\|$. Since $\mathfrak R$ is norm dense in
$B$ (Lemma~\ref{l:dense}(i)), $\phi$ has a unique norm-continuous linear
extension $\bar\phi$ to $B$, and $\|\bar\phi\|\le1$.

$\bar\phi$ is positive: if $a\in B_+$, then by Lemma~\ref{l:dense}(i) there
are positive $s_m\in\mathfrak R$ with $\|s_m-a\|\to0$, and
$\bar\phi(a)=\lim_m\phi(s_m)\ge0$ by Lemma~\ref{1.12.51}(iii). Moreover
$\bar\phi({\bf 1})=\phi({\bf 1})=1$. Hence $\bar\phi$ is a state on $B$.

$\bar\phi$ extends $\mu$: let $p\in P(B)$. By
Lemma~\ref{l:dense}(i) there is a sequence $(p_j)\subseteq P(\mathfrak R)$
with $\|p_j-p\|\to0$. By Proposition~\ref{p:continuity}, $\mu(p_j)\to\mu(p)$,
and by Lemma~\ref{1.12.51}(v), $\phi(p_j)=\mu(p_j)$. Therefore
\[
\bar\phi(p)=\lim_{j\to\infty}\phi(p_j)=\lim_{j\to\infty}\mu(p_j)=\mu(p).
\]

\emph{Uniqueness.} If $\rho_1,\rho_2$ are states on $B$ with
$\rho_1|_{P(B)}=\rho_2|_{P(B)}=\mu$, then $\rho_1=\rho_2$ on the real
linear span of $P(\mathfrak R)\subseteq P(B)$, which is norm dense in $B$ by
Lemma~\ref{l:dense}(ii). Since states are bounded, $\rho_1=\rho_2$.

Thus $\rho=\bar\phi$ is the unique state on $B$ with
$\rho|_{P(B)}=\mu$.
\end{proof}

\begin{remark}
The proof uses only that $X$ is a totally disconnected compact Hausdorff
space (through its clopen base and the description of central projections
of $B$), together with Theorem~\ref{1.12.4} for $M$.
\end{remark}

\medskip

By \cite{BunceWright1985}, \cite{BunceWright1989} a measure on projections of the Jordan algebra $M_3(\mathbb{O})$ of self-adjoint $3\times 3$ matrices over octanionean algebra $\mathbb{O}$ is extended to a state on $M_3(\mathbb{O})$. Therefore the following theorem can be proved similar to the proof of Theorem \ref{1.12.5}.

\begin{theorem} \label{1.12.62}
Let $X$ be an extremely disconnected compact and $C(X,M_3(\mathbb{O}))$ the $AJW$-algebra of type {\rm I}$_3$
of continuous mappings from $X$ to $M_3(\mathbb{O})$. Then every probability measure on $C(X,M_3(\mathbb{O}))$ admits a unique extension to a state on $C(X,M_3(\mathbb{O}))$.
\end{theorem}

Theorem \ref{1.12.6} follows by Theorem \ref{1.12.5}.

\noindent
\begin{theorem} \label{1.12.6}
Let $A$ be an $AJW$-algebra of type {\rm I}$_n$, where $n$ is a natural number $\geq 3$. Then every probability measure on $A$ admits a unique extension to a state on $A$.
\end{theorem}

\medskip

\noindent
\begin{proof}
By known theorems, the algebra $A$ decomposes as a direct sum
$$ A=A_1\oplus A_2\oplus A_3 $$
of $AJW$-algebras $A_1,A_2,A_3$ isometrically isomorphic to algebras of the form $C(X,M)$, where $X$ is an extremally disconnected compact space and either $M=B(H_\mathbb{F})_{sa}$, with $H_\mathbb{F}$ a Hilbert space over $\mathbb{F}$ of dimension $n\geq 3$ and $\mathbb{F}=\mathbb{R}, \mathbb{C}, \mathbb{H}$, or $M=M_3^8$ (when $n=3$). Hence it suffices to prove the theorem for $C(X,M)$. For the special Jordan matrix algebras, the
assertion follows from Theorem~\ref{1.12.5} and the
canonical identification established above.

For the exceptional Albert algebra, the
assertion follows from Theorem~\ref{1.12.62}.
This ends the proof.
\end{proof}

\medskip

\noindent An $AJW$-algebra $A$ is said to be of {\it bounded type} {\rm I}$_{fin}$ if $A=A_1\oplus A_2\oplus\dots\oplus A_r$, where each $A_i$ is an algebra of type {\rm I}$_{n_i}$ for some positive integer $n_i$. The following result also follows from Theorem \ref{1.12.6}.
\medskip

\noindent
\begin{corollary}  \label{1.12.7}
Let $A$ be an $AJW$-algebra of bounded type {\rm I}$_{fin}$ without direct summands of type {\rm I}$_2$. Then every probability measure on $A$ admits a unique extension to a state on $A$.
\end{corollary}

\end{document}